\documentclass[a4paper,11pt]{article}
\usepackage[utf8]{inputenc}
\usepackage[english]{babel}

\usepackage{amsmath}
\usepackage{amsfonts}
\usepackage{amssymb}
\usepackage{amsthm}
\usepackage{mathrsfs}
\usepackage{cite}
\usepackage{calrsfs,authblk}
\usepackage{comment}

\allowdisplaybreaks

\usepackage[dvipsnames]{xcolor}
\usepackage{tikz}
\usetikzlibrary{arrows.meta}
\usetikzlibrary{calc}

\pgfmathsetseed{3}

\usepackage{enumitem}
\usepackage{graphicx}
\usepackage{hyperref}
\usepackage{tikz}
\usepackage{array}
\usepackage{multirow}
\usepackage{xcolor}
\usepackage{float}
\usepackage{caption}
\usepackage{subcaption}
\usepackage{titlesec}
\usepackage[Conny]{fncychap}
\usepackage[T1]{fontenc}
\usepackage{fancyhdr}
\usepackage{geometry}
\usepackage{eso-pic}
\usepackage{tabto}

\newcommand{\walkpanel}[2]{%
  \begin{tikzpicture}[x=0.78cm,y=0.78cm,baseline=(current bounding box.center)]
    \path (-0.6,-0.6) rectangle (4.6,5.0);

    \node[font=\footnotesize\bfseries,align=center,text width=3.8cm]
      at (2,4.55) {#1};

    \draw[step=1,gray!20,thin] (0,0) grid (4,4);

    \foreach \a in {0,...,4}{
      \foreach \b in {0,...,4}{
        \fill[gray!35] (\a,\b) circle (0.035);
      }
    }

    \draw[-{Latex[length=1.8mm]},gray!75,line width=0.65pt] (0,0) -- (4.25,0);
    \draw[-{Latex[length=1.8mm]},gray!75,line width=0.65pt] (0,0) -- (0,4.25);

    \fill[black] (2,2) circle (0.09);

    \foreach \dx/\dy in {#2}{
      \draw[-{Latex[length=2.4mm,width=1.7mm]},
            RoyalBlue!90!black,line width=1.2pt]
        (2,2) -- ({2+\dx},{2+\dy});
    }
  \end{tikzpicture}%
}

\renewcommand{\geq}{\geqslant}
\renewcommand{\leq}{\leqslant}
\renewcommand{\epsilon}{\varepsilon}

\let\OLDthebibliography\thebibliography
\renewcommand\thebibliography[1]{
  \OLDthebibliography{#1}
  \setlength{\parskip}{0pt}
  \setlength{\itemsep}{3pt plus 0.3ex}
}

\hypersetup{colorlinks=true,    linkcolor=MyDarkBlue,
	citecolor=BrickRed,       filecolor=BrickRed,       urlcolor=darkgreen
}
\usepackage{color}
\definecolor{darkgreen}{rgb}{0,0.4,0}
\definecolor{MyDarkBlue}{rgb}{0,0.08,0.85}
\definecolor{BrickRed}{rgb}{0.8,0.08,0}

\newtheorem{theorem}{Theorem}
\newtheorem{lemma}[theorem]{Lemma}
\newtheorem{remark}[theorem]{Remark}

\newtheorem{proposition}[theorem]{Proposition}

\newtheorem{definition}[theorem]{Definition}
\newtheorem*{conj}{Conjecture}

\author[1]{Viet Hung Hoang}
\author[2]{Kilian Raschel}
\affil[1]{Faculty of Fundamental Science, Industrial University of Ho Chi Minh City, Vietnam, \href{mailto:hoangviethung@iuh.edu.vn}{\texttt{hoangviethung@iuh.edu.vn}}}
\affil[2]{Institut Denis Poisson, Université de Tours et Université d'Orléans, CNRS, France, \href{mailto:raschel@math.cnrs.fr}{\texttt{raschel@math.cnrs.fr}}}
\title{\vspace{-1cm}\textbf{Survival probabilities for random walks in cones: the vanishing-drift regime}}

\begin{document}
\maketitle

\begin{abstract}
We investigate how the probability that a random walk remains forever inside a cone vanishes as its drift tends to zero. Motivated by the Brownian setting, we conjecture a polynomial decay whose exponent is determined by the geometry of the cone and the covariance of the walk. We establish this conjecture for small-step random walks in the quarter plane, using methods from complex analysis and the degeneration of elliptic curves. We also investigate several explicit examples, and illustrate the limitations of this polynomial behavior. Our results show a connection between persistence probabilities, harmonic functions, and the geometry of the underlying cone.
\end{abstract}



\section{Introduction and main results}
\label{sec:introduction}

\paragraph{A glimpse of our results.}
Consider a cone $C\subset \mathbb R^d$ and a random walk $(S_n)_{n\geq 0}$ in $\mathbb R^d$ starting from a point $S_0=x$ in the interior of the cone. By definition, the infinite persistence (or survival)\ probability is given by
\begin{equation}
\label{eq:infinite_persist}
    \mathbb P_x(\tau_C=\infty),
\end{equation}
where $\tau_C=\inf\{ n\geq 0 : S_n\notin C\}$ denotes the first exit time from the cone. 

It is well known that if the drift $\vec d=\mathbb E(S_{n+1}-S_n)$ of the random walk belongs to the interior of the cone, then, under general assumptions, the probability \eqref{eq:infinite_persist} of never exiting the cone is strictly positive (see \cite[Lem.~3.1]{GaRa-23} for a precise statement; see also \cite{Ga-07}). On the other hand, by a classical fluctuation argument, this same probability is zero when the drift is zero. In this paper, we address the following question: 
\begin{quote}
    \textit{How fast does the infinite survival probability \eqref{eq:infinite_persist} tend to zero as the drift tends to zero?}
\end{quote}
We consider the most generic situation, where the drift tends to zero while remaining strictly inside the cone (thereby avoiding, for example, situations where the drift approaches zero tangentially to the boundary of the cone). We will formulate a conjecture that applies to a broad class of cones and random walks, and prove it in the particular setting of lattice random walks with small steps in the quarter plane. 

\paragraph{Motivations.} 
Our problem is motivated by several considerations. First, it belongs to the broad class of persistence problems, which have their origins in statistical physics and arise in a wide variety of stochastic systems \cite{Bray-13}. Persistence refers to the probability that a stochastic process maintains a given property over a prescribed period of time. While persistence exponents traditionally describe the decay of such probabilities as time tends to infinity, our question concerns a different, but closely related, asymptotic regime: we investigate how the infinite-time persistence probability \eqref{eq:infinite_persist} vanishes as the drift approaches zero. 

A second motivation comes from pursuit models on the line (as the  lamb and lions problem), see e.g.\ \cite{RaTr-09}. When a prey starts ahead of several predators, its distances from them form a process in the positive orthant, and the first vanishing distance corresponds to capture, provided that particles cannot cross without meeting. 
A drift pointing into the orthant describes a favorable regime in which the prey moves away from
each predator on average; letting this drift vanish
quantifies how the probability of escaping forever decreases as this advantage disappears.

Thirdly, with a non-zero drift, the killed walk has infinitely many minimal positive harmonic functions \cite{Ig-10,Ig-24}, the survival probability being
one of them, whereas without drift the positive harmonic function is unique up to a constant \cite{Du-22}. In the quarter plane, an exponential change of
measure transfers our asymptotics to the minimal harmonic functions associated with interior directions (Section~\ref{subsec:other_harmonic}): after normalization, they all converge to the zero-drift harmonic function $V$.
Consequently, the Doob transforms $P(x,y)\frac{f(y)}{f(x)}$ converge to
$P_0(x,y)\frac{V(y)}{V(x)}$: the walks conditioned to stay in the cone converge to the
centered walk conditioned via $V$.

\paragraph{Two motivating situations.} To present our conjecture and the ideas that led us to formulate it, we consider two main situations. The first is that of one-dimensional random walks; let $X$ denote the law of the increments. In this case, the cone is the positive half-line $C=(0,\infty)$. For lattice skip-free random walks (with the only negative jump equal to $-1$ and arbitrary non-negative jumps), if the drift $\vec d$ is positive, then the survival probability $\mathbb P_x(\tau_C=\infty)$ starting from $x\geq 1$ is given by
$
1-e^{t_0x},
$
where $t_0<0$ is the unique non-zero solution of the Laplace transform equation
$
\mathbb E(e^{tX})=1
$.
A Taylor expansion of the Laplace transform immediately yields that as $\vec d\to 0$,
$
t_0\sim -\frac{2\vec d}{\mathbb E(X^2)}
$.
It follows that, as the drift $\vec d$ tends to zero,
\[
\mathbb P_x(\tau_C=\infty)
\sim
\frac{2\vec d\,x}{\mathbb E(X^2)},
\]
showing that the survival probability decreases linearly with the drift.

The second context is that of Brownian motion in a cone.
An exact expression for its infinite survival probability
is available in terms of the heat kernel of the cone;
see \cite[Thm.~C]{GaRa-14}.
Let $u$ denote the r\'eduite of the cone and $p$ its
homogeneity exponent, with the normalization specified
in Section~\ref{subsec:harmonic_normalization}.
For Brownian motion with identity covariance matrix
and drift $\vec d$ tending to zero along a fixed
direction in the interior of $C$, this gives
\begin{equation}
\label{eq:BM_asymp_survi}
\mathbb P_x(\tau_C=\infty)
\sim \kappa_{d,p}
u(x)u(\vec d)=\kappa_{d,p}\,|\vec d|^p
u(x)u\left(\frac{\vec d}{|\vec d|}\right).
\end{equation}
The constant $\kappa_{d,p}$ is given explicitly
in \eqref{eq:brownian-small-drift}.

\paragraph{Main results.}

We conjecture that an asymptotic behavior analogous to
\eqref{eq:BM_asymp_survi} holds for random walks.
Since we do not seek optimal hypotheses here, we restrict attention
to open convex cones with sufficiently regular boundary.
We refer to \cite{DeBlassie-86,BaSm-97,GaRa-14,DeWa-15}
for classical technical assumptions under which one may reasonably
expect uniform results to hold.

Consider a family of random walks on $\mathbb Z^d$, indexed by
$t\in[0,t_0]$, whose increment distributions converge as $t\to0$
to that of a centered walk with positive-definite covariance
matrix $\Sigma$. Assume that each transition probability is twice
right-differentiable at $t=0$, and that the drift $\vec d(t)$
and covariance matrix $\Sigma_t$ satisfy
\[
\vec d(t)=tm+o(t),
\qquad
\Sigma_t=\Sigma+O(t),
\qquad t\to0,
\]
for some fixed $m$ in the interior of $C$.
We further assume that all these walks are irreducible when killed
upon leaving $C$ (that is, any two points of $C\cap\mathbb Z^d$
can be connected by a path staying in $C$ with positive probability),
and that their increments have uniformly bounded polynomial moments
of sufficiently high order.

Let $V$ be the positive harmonic function of the limiting centered
walk killed upon leaving $C$, unique up to a multiplicative constant
under the hypotheses of \cite[Cor.~4.2]{Du-22}.
Choose $A$ such that $A\Sigma A^\top=I_d$, let $u$ be the
normalized réduite of $AC$, and set $h=u\circ A$, with homogeneity
exponent $p$.
We normalize $V$ by matching its asymptotic behavior to that of $h$
along fixed interior directions; see
Section~\ref{subsec:harmonic_normalization}.

\begin{conj}
Denote $\kappa_{d,p}=2^{1-p}\pi^{d/2}/\Gamma(p+d/2)$. Under the above assumptions, for every fixed $x\in C\cap\mathbb Z^d$, we have
\begin{equation}
\label{eq:main_asymptotics}
\mathbb P_x(\tau=\infty)
\sim \kappa_{d,p}\,|\vec d|^p V(x)
h\left(\frac{\vec d}{|\vec d|}\right).
\end{equation}
\end{conj}
Note that the conjectured constant $\kappa_{d,p}$ in \eqref{eq:main_asymptotics} is the same
as the one appearing in the Brownian case, see \eqref{eq:BM_asymp_survi}.
\begin{theorem}
\label{thm:main}
The conjecture holds for random walks with small steps
in the quarter plane satisfying
Assumptions~\ref{hyp1-jumps}--\ref{hyp3-jumps} below.
\end{theorem}

The appearance of both a discrete harmonic function and its Brownian
counterpart in \eqref{eq:main_asymptotics} has a precedent in the
asymptotics of the Green function for a random walk in a cone. A
similar factorization appears when the starting point $x$ is fixed and the endpoint $y$ tends to infinity inside the cone \cite[Thm.~1.1]{Du-22} (see also \cite{RaTa-20}).

The exponent $p$ in \eqref{eq:main_asymptotics} can be explained heuristically. For a drift $\vec d=tm$, the displacement $ntm$ is negligible compared with the
fluctuations, of order $\sqrt n$, as long as $n\ll t^{-2}$. Until then, the walk
behaves like a centered walk, whose survival probability satisfies
$\mathbb P_x(\tau_C>n)\sim cV(x)n^{-p/2}$ by \cite{DeWa-15}. After that time the drift takes over, and a walk still inside the cone escapes to infinity with
probability bounded away from zero. Surviving forever thus roughly amounts to
surviving up to time $t^{-2}$, which has probability of order $t^p$. This heuristic gives the exponent, but neither the constant nor the dependence on
the drift direction.

Our proof of Theorem~\ref{thm:main} uses methods from complex analysis and relies on explicit analytic representations available for small-step random walks in the quarter plane. The connection with zero-drift survival suggested by the heuristic makes a probabilistic
approach along the lines of \cite{DeWa-15} a natural approach for
extending the theorem to more general cones and higher dimensions. We leave this question for future research.

\paragraph{Sketch of the proof.}
The survival probability is clearly a positive harmonic function for the walk killed on the axes. The representation of Lecouvey and Raschel in \cite{LeRa-16} expresses its generating function in terms of a
conformal mapping involving elliptic functions, up to a global multiplicative constant.
To fix that constant, we start the random walk at $(i,1)$ and let $i\to\infty$ with
the drift being fixed. In this limit, survival depends only on the
vertical coordinate, whose absorption probability is explicit.
Comparing this limit with the conformal representation expresses the
constant in terms of the vertical drift and a derivative of the
conformal map.

As the drift vanishes, one of the two periods of the elliptic functions diverges, and in this regime elliptic functions reduce to classical trigonometric functions.
Expansions of the periods show that the elliptic nome $q$ is of order $t^{p}$, which is the decay announced in Theorem~\ref{thm:main}.  The Fourier expansion of Weierstrass elliptic functions in terms of the nome then gives the leading asymptotics of the normalizing
constant, including its trigonometric dependence on the drift
direction. We identify this angular factor with that of the Brownian
harmonic function $h$. Finally, after division by the normalizing constant, the generating function of survival probabilities converges to a multiple of that of the centered walk's harmonic function $V$. 

\paragraph{Organization of the paper.}
In Section~\ref{sec:model_preliminaries}, we introduce the
class of random walks under consideration and recall the
main analytical tools, including the kernel, its associated
algebraic curve, and the representation of positive minimal
harmonic functions.

Section~\ref{sec:vanishing_drift} is devoted to the
vanishing-drift asymptotics of the branch points, the
elliptic periods, and the conformal gluing function. These estimates are combined in Section~\ref{sec:proof_main} to prove Theorem~\ref{thm:main}.

In Section~\ref{sec:explicit_examples}, we illustrate
our results through several explicit models, highlighting
the roles of the discrete and continuous harmonic functions.
In Section~\ref{sec:brownian}, we do an excursion in Brownian motion theory and investigate the
small-drift asymptotics for Brownian motion.
Finally, Section~\ref{sec:limitations} discusses extensions and limitations of our results, with particular emphasis on positive minimal harmonic functions, tangential drift directions, and extreme directions of the Martin boundary.

\section{Model description and analytical preliminaries}
\label{sec:model_preliminaries}

Before turning to our asymptotic analysis, we collect in this expository
section the main definitions, known results, and analytical
tools needed throughout the paper. 

We first describe precisely the class of random walks in the
quarter plane under consideration in
Section~\ref{subsec:model_description}. We then introduce
the kernel and its associated algebraic functions in
Section~\ref{subsec:kernel_roots}.
Next, in Section~\ref{subsec:construction_harmonic}, we recall
a crucial result of Lecouvey and Raschel \cite{LeRa-16},
which gives a semi-explicit representation of all positive
minimal harmonic functions of the killed random walk,
including the infinite survival probability \eqref{eq:infinite_persist}.
This representation relies heavily on a special conformal
mapping, whose
properties and explicit elliptic representation are reviewed
in Section~\ref{subsec:conformal_gluing}. In Section~\ref{subsec:harmonic_normalization} we introduce the Brownian harmonic function and recall some of its properties.

\subsection{Model description}
\label{subsec:model_description}

\begin{figure}[ht!]
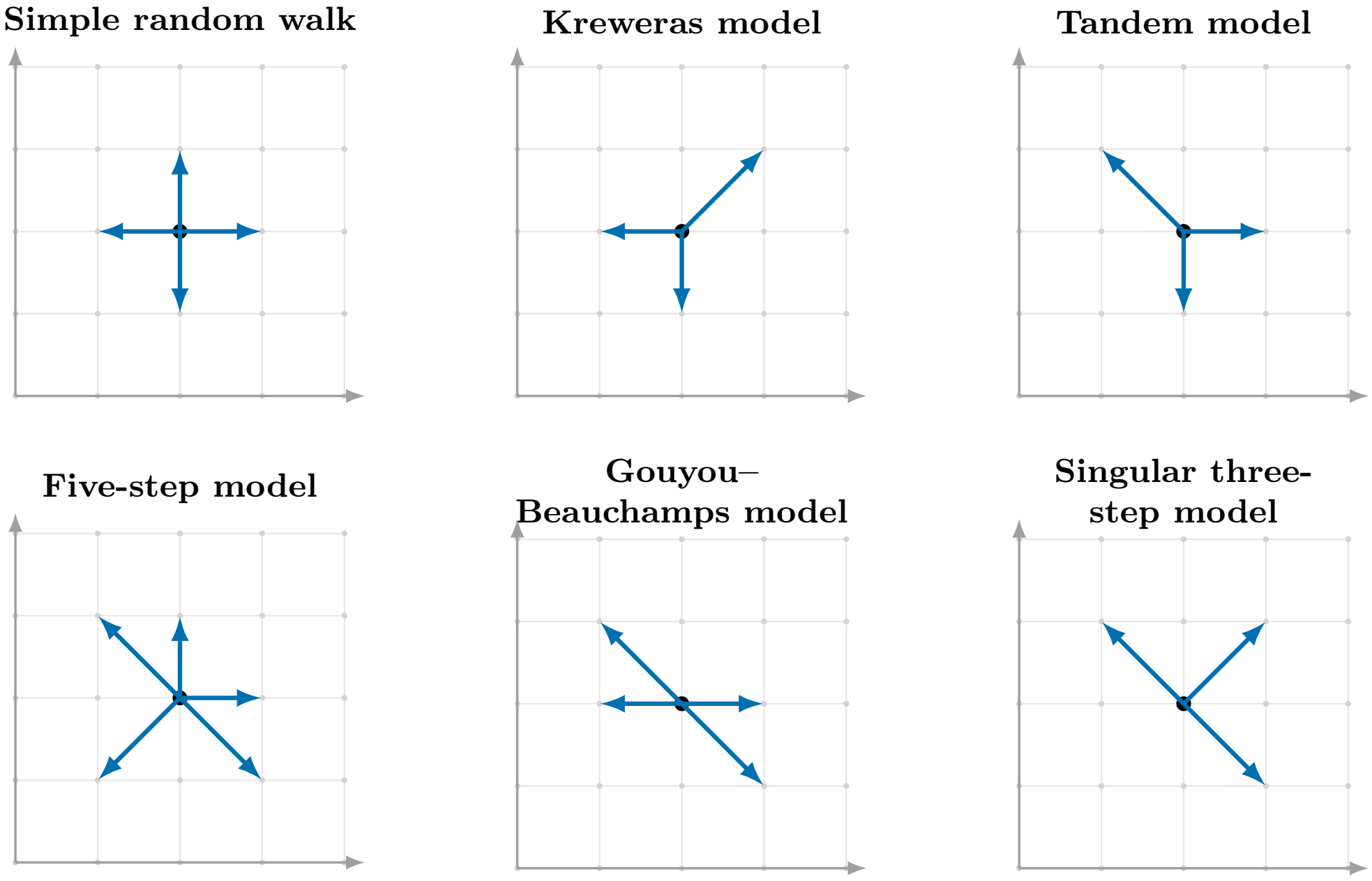

\centering
\setlength{\tabcolsep}{10pt}
\renewcommand{\arraystretch}{1.2}
\begin{tabular}{ccc}
  \walkpanel{Simple random walk}
    {1/0,-1/0,0/1,0/-1}
  &
  \walkpanel{Kreweras model}
    {1/1,-1/0,0/-1}
  &
  \walkpanel{Tandem model}
    {1/0,0/-1,-1/1}
  \\[3mm]
  \walkpanel{Five-step model}
    {1/0,0/1,-1/-1,-1/1,1/-1}
  &
  \walkpanel{Gouyou--Beauchamps model}
    {-1/0,1/0,-1/1,1/-1}
  &
  \walkpanel{Singular three-step model}
    {1/1,-1/1,1/-1}
\end{tabular}
\caption{Six step sets. Arrows indicate the admissible increments from a point in the interior of the quarter plane. The first, third, fourth and fifth models are considered in Section~\ref{sec:explicit_examples}. The singular three-step model does not satisfy Assumption~\ref{hyp2-jumps}, and its small-drift survival asymptotics is therefore not covered by Theorem~\ref{thm:main}. }
\label{fig:walk-step-sets}
\end{figure}

We consider a family of random walks $(S_n)_{n\geq 0}$ on
$\mathbb Z^2$, whose transition probabilities depend on a
parameter $t \in[0,t_0]$ and are assumed to be at least twice
differentiable with respect to $t$ at $t=0$.
 We write
\[
 p_{k,\ell}(t)
 =\mathbb P\bigl(S_{n+1}-S_n=(k,\ell)\bigr),
 \qquad (k,\ell)\in\mathbb Z^2.
\]
The dependence on $t$ will generally be omitted from the notation,
so that we write $p_{k,\ell}$ instead of $p_{k,\ell}(t)$.
Of course, $p_{k,\ell}\geq0$ and
$\sum_{k,\ell}p_{k,\ell}=1$.
Throughout, we make the following assumptions:
\begin{enumerate}
  \item\label{hyp1-jumps}
  For any $t\geq 0$, $p_{k,\ell}=0$ whenever $|k|>1$ or $|\ell|>1$.
  This is the \emph{small-step assumption}: all jumps are to
  neighboring lattice points. We assume that $p_{0,0}=0$, which is without loss of generality.

  \item\label{hyp2-jumps}
  For any $t\geq 0$, there are no three consecutive zeros in the cyclic (clockwise) list
  \[
    p_{1,1},\ p_{1,0},\ p_{1,-1},\ p_{0,-1},\
    p_{-1,-1},\ p_{-1,0},\ p_{-1,1},\ p_{0,1}.
  \]
 This is a \emph{non-degeneracy} (or \emph{non-singularity})
assumption: it ensures that the allowed jumps are not
confined to any closed half-plane. We further assume that for all $t\geq0$,
\[
p_{1,1}+p_{1,-1}+p_{-1,-1}+p_{-1,1}<1.
\]
This additional non-diagonality condition rules out walks with
exclusively diagonal jumps, which are not \emph{irreducible} on the
underlying state space.

  \item\label{hyp3-jumps}
  There are fixed constants $m_1,m_2>0$ such that as $t\to0$, the drift satisfies
  \[
    \sum_{k,\ell}k\,p_{k,\ell}(t)=m_1t+o(t),\qquad
    \sum_{k,\ell}\ell\,p_{k,\ell}(t)=m_2t+o(t).
  \]
  Thus the drift tends to zero along a fixed direction strictly
  inside the quarter plane.
\end{enumerate}
See Figure~\ref{fig:walk-step-sets} for a few examples of walk models satisfying the above assumptions.

Throughout the paper, we consider the random walk starting
from a point $(i,j)$ in the interior of the quarter plane,
that is, $i,j\geq 1$. We define its first exit time by
\begin{equation*}
\tau = \tau_{\mathbb N^2}=\inf\{n\geq 0:S_n\notin\mathbb N^2\}.
\end{equation*}
Since the walk has small steps, $\tau$ is the first
time at which either coordinate reaches zero.

Our main object of interest is the infinite survival probability
$\mathbb P_{(i,j)}(\tau=\infty)$, for a starting point
$(i,j)$ in the interior of the quarter plane, as already
introduced in \eqref{eq:infinite_persist} for general cones.
We emphasize that this probability implicitly depends on
the parameter $t$ through the transition probabilities.

\subsection{The kernel and its roots}
\label{subsec:kernel_roots}
Our analysis of the bivariate generating function of the infinite survival probability relies on its functional equation~\eqref{eq:functional_equation_harmonic} and the associated kernel, defined by
\begin{equation}
\label{eq:def_L}
     L(x,y)= x y\left( \sum_{-1\leq k,\ell \leq 1}p_{k,\ell }x^{-k} y^{-\ell}  -1\right).
\end{equation}
The kernel can also be written as
     \begin{equation}
     \label{eq:alternative_definition_L}
          L(x,y) = \alpha (x) y^{2}+ \beta (x) y + \gamma (x) = \widetilde{\alpha }(y) x^{2}+
          \widetilde{\beta }(y) x + \widetilde{\gamma }(y),
     \end{equation}
where 
          \begin{equation*}
           \label{def_a_b_c}
          \left\{\begin{array}{rll}
\alpha (x)&=&  p_{-1,-1}x^{2}+ p_{0,-1}x+ p_{1,-1},\\
                \beta(x)  &=& p_{-1,0}x^{2}- x+ p_{1,0},\\
               \gamma(x)  &=& p_{-1,1}x^{2}+ p_{0,1}x+ p_{1,1},\\
               \widetilde{\alpha }(y)  &=&  p_{-1,-1}y^{2}+ p_{-1,0}y+ p_{-1,1},\\
               \widetilde{\beta}(y)  &=& p_{0,-1}y^2- y+ p_{0,1},\\
               \widetilde{\gamma}(y)  &=& p_{1,-1}y^{2}+ p_{1,0}y+ p_{1,1}.\end{array}\right.
     \end{equation*}
We further introduce
     \begin{equation}
     \label{def_d}
          \delta (x)=\beta (x)^{2}-4\alpha (x) \gamma(x)\qquad \text{and}
          \qquad \widetilde{\delta }(y)=
          \widetilde{\beta }(y)^{2}-4
          \widetilde{\alpha }(y)\widetilde{\gamma }(y),
     \end{equation}
which are the discriminants of the polynomial $L(x,y)$ as a function of $y$ and $x$, respectively. 
The following facts regarding the above discriminants are proved in \cite[Chap.~2]{FaIaMa-17}.

Under Assumptions~\ref{hyp1-jumps} and~\ref{hyp2-jumps},
the discriminant $\delta$ is a polynomial of degree either
three or four; see \cite[Chap.~2]{FaIaMa-17}.
We denote its roots by $x_1,\ldots,x_4$ when
$\deg\delta=4$, and by $x_1,x_2,x_3$ when
$\deg\delta=3$. In the latter case, we adopt the convention
$x_4=\infty$.
In both cases, the roots are labeled so that
\begin{equation*}
 |x_1|\leq |x_2|\leq |x_3|\leq |x_4|,
\end{equation*}
with
\[
x_1\in[-1,1),\qquad x_2,x_3>0,\qquad
x_4\in(1,\infty)\cup(-\infty,-1]\cup\{\infty\}.
\]
The discriminant $\widetilde\delta$ and its roots
$y_1,\ldots,y_4$ are described analogously, with the same
convention when $\deg\widetilde\delta=3$.

In what follows, we define the algebraic functions $X(y)$ and $Y(x)$ by $L(X(y),y)=0$ and $L(x,Y(x))=0$. With~\eqref{eq:alternative_definition_L} and~\eqref{def_d} we have the obvious expressions
\begin{equation}
\label{eq:expression_X_Y}
          X(y)=\frac{-\widetilde \beta(y)\pm {\sqrt{\widetilde\delta(y)}}}{2 \widetilde \alpha(y)},
          \qquad Y(x)=\frac{-\beta(x)\pm \sqrt{\delta(x)}}{2 \alpha(x)}.
\end{equation}
The functions $X(y)$ and $Y(x)$ both have two branches, called $X_0,X_1$ and $Y_0,Y_1$, which are meromorphic on the cut planes $\mathbb C\setminus ([y_1,y_2]\cup[y_3,y_4])$ and $\mathbb C\setminus([x_1,x_2]\cup[x_3,x_4])$, respectively. The numbering of the branches can be chosen so as to satisfy $\vert X_0(y)\vert \leq \vert X_1(y)\vert$ (resp.\ $\vert Y_0(x)\vert \leq \vert Y_1(x)\vert$) on the whole of the cut planes, see \cite[Thm.~5.3.3]{FaIaMa-17}. The points $x_1,\ldots,x_4$ are also referred to as the
branch points of the algebraic function $Y(x)$, and
similarly $y_1,\ldots,y_4$ for $X(y)$.
In particular, when the corresponding discriminant has
degree three, infinity is a branch point, which explains
the convention adopted above.

\subsection{A construction of discrete harmonic functions}
\label{subsec:construction_harmonic}


It is well known that for random walks killed upon leaving the quarter plane with drift inside the cone, there are infinitely many minimal positive harmonic functions; see \cite{Ig-10}. The infinite survival probability is one of them. A construction of such functions for small-jump random walks was given in \cite{LeRa-16} and serves as the starting point of our analysis. We therefore devote this section to recalling the relevant elements of this construction in order to present an explicit expression for the bivariate generating function of minimal positive harmonic functions. The identification of the infinite survival probability among these functions will be postponed to Lemma~\ref{lem:alpha_asymptotics}.

We begin by recalling the definition and general properties of \emph{conformal gluing functions}.
Let $\mathcal M$ be a Jordan curve in the Riemann sphere
$\widehat{\mathbb C}$, invariant under complex conjugation, and
let $\mathcal D_{\mathcal M}$ denote one of the two connected
components of $\widehat{\mathbb C}\setminus\mathcal M$.
We write
$\overline{\mathcal D}_{\mathcal M}
=\mathcal D_{\mathcal M}\cup\mathcal M$.

\begin{definition}
\label{def:conformal_gluing}
A conformal gluing function $w$ for $\mathcal D_{\mathcal M}$ is a
function meromorphic and injective on $\mathcal D_{\mathcal M}$,
continuous on $\overline{\mathcal D}_{\mathcal M}$ except at finitely
many points, and satisfying
\[
  w(x)=w(\overline{x}),\qquad x\in\mathcal M.
\]
\end{definition}

Any M\"obius transform $(aw+b)/(cw+d)$, $ad-bc\neq0$, of a conformal gluing
function is again one, for the same domain. For instance, $x/(x-1)^2$ and $x+1/x$ are conformal gluing functions for the unit disc.

In our setting, the relevant curve (which may be unbounded) is
\begin{equation*}
  \mathcal M=X([y_1,y_2])
  =X_0([y_1,y_2])\cup X_1([y_1,y_2]),  
\end{equation*}
where $X_0$ and $X_1$ are the algebraic branches introduced in \eqref{eq:expression_X_Y}. Since the discriminant $\widetilde\delta$ is non-positive on $[y_1,y_2]$,
these branches are complex conjugates on this interval,
so $\mathcal M$ is invariant under complex conjugation.

Following \cite{FaIaMa-17} (see in particular \cite[Thm.~5.3.3(i)]{FaIaMa-17}), we choose $\mathcal D_{\mathcal M}$ to be the connected component of $\widehat{\mathbb C}\setminus\mathcal M$ containing the segment $[x_1,x_2]$, and we normalize $w$ to have a pole at $x_1$.
By injectivity, this pole is simple and is the only one in
$\mathcal D_{\mathcal M}$.

We are now ready to recall the representation of positive minimal
harmonic functions obtained in \cite{LeRa-16}. Given such a function
$f=\{f(i,j)\}_{i,j\geq 1}$, we introduce its bivariate generating function
\[
  H(x,y)=\sum_{i,j\geq1}f(i,j)x^{i-1}y^{j-1},
\]
together with its two sectional generating functions $H(x,0)$
and $H(0,y)$.
By harmonicity, these generating functions satisfy the functional
equation
\begin{equation}
\label{eq:functional_equation_harmonic}
  L(x,y)H(x,y)
  =L(x,0)H(x,0)+L(0,y)H(0,y)-p_{1,1}f(1,1).
\end{equation}
Thus, the determination of $H(x,y)$ reduces to that of the sectional generating functions. The main result of \cite{LeRa-16} provides explicit expressions for the latter in terms of the conformal gluing function $w$, thereby parametrizing the family of positive minimal harmonic functions, up to a multiplicative constant, by a real parameter. Combining these expressions with the above functional equation, we obtain the following reformulation.

\begin{proposition}[see \cite{LeRa-16}]
\label{thm:main_2_complete}
For each $s\in[x_2,X(y_2)]$, there exists a positive minimal
harmonic function $f_s$, unique up to a positive multiplicative
constant, whose bivariate generating function satisfies
\begin{equation}
\label{eq:our_result_shows}
H_s(x,y)
  =\alpha \frac{W_s(x,y)}{L(x,y)}.
\end{equation}
Here $W_s(x,y)$ and the constant $\alpha=\alpha(s)$ are given by
\begin{equation*}
    W_s(x,y) = \frac{1}{w(x)-w(s)} - \frac{1}{w(X_0(y))-w(s)} \qquad\text{and}\qquad
    \alpha = f_s(1,1) \times \frac{ \displaystyle \partial _x^m L(0,0) }{ \displaystyle \partial _x^mW_s(0,0)},
\end{equation*}
where $m\in\{0,1,2\}$ is the order of vanishing of both $L(x,0)$ and $W_s(x,0)$ at $0$. Conversely, every positive minimal harmonic function is obtained
in this way, up to a positive multiplicative constant.
\end{proposition}

Identifying the parameter $s$ and the constant $\alpha$ corresponding to the infinite survival probability will allow us to recover its generating function from the above formulas. We also note that the representation in Proposition~\ref{thm:main_2_complete} is invariant under M\"obius transforms of the conformal gluing function $w$.

\begin{remark}\label{rem:invariant under Mobius transform}
Replacing $w$ by a M\"obius transform $(aw+b)/(cw+d)$, with
$ad-bc\neq 0$, only multiplies $W_s$ by a non-zero constant,
whenever the resulting expressions are defined. Thus the ratio
\[
  \frac{W_s(x,y)}
  {\partial _x^m W_s(0,0)}
\]
is independent of the choice of $w$ within its equivalence class.
This freedom allows us to choose a convenient explicit
representation of $w$ in the next subsection.
\end{remark}

\subsection{The zero set of the kernel and the conformal gluing function}
\label{subsec:conformal_gluing}

To specify our choice of the conformal gluing function $w$, we first recall that the kernel curve is the algebraic curve
\[
\bigl\{(x,y)\in\mathbb C^2:L(x,y)=0\bigr\},
\]
where $L$ is defined in \eqref{eq:def_L}.
Under Assumptions~\ref{hyp1-jumps}--\ref{hyp3-jumps},
the associated Riemann surface has genus one for all sufficiently
small $t>0$, since the drift is non-zero; see
\cite[Lem.~2.3.10]{FaIaMa-17}.

More specifically, setting $z=2\alpha(x)y+\beta(x)$ rewrites the equation $L(x,y)=0$ as $z^2=\delta(x)$. We then introduce the rational transformation
\begin{equation}
\label{eq:formula_g}
    g(x)=
    \begin{cases}
    \displaystyle
    \frac{\delta''(x_4)}{6}
    +\frac{\delta'(x_4)}{x-x_4}
    & \text{if }x_4\neq\infty,\\[2mm]
    \displaystyle
    \frac{\delta''(0)+\delta'''(0)x}{6}
    & \text{if }x_4=\infty.
    \end{cases}
\end{equation}
The change of variables $u=g(x)$ and $v=-2g'(x)z$ transforms this equation into the Weierstrass normal form
$v^2=4u^3-G_2u-G_3$, for suitable constants $G_2,G_3$.
The classical elliptic uniformization of this cubic therefore gives
\begin{equation*}
    \bigl(g(x), -2g'(x)z\bigr) = \bigl(\wp_{1,2}(\omega),
    \wp'_{1,2}(\omega)\bigr),
\end{equation*}
with $\wp_{1,2}$ being the Weierstrass elliptic function 
\begin{equation}
\label{eq:def_wp}
    \wp_{1,2}(z)
    =\frac{1}{z^2}
    +\sum_{(m,n)\in\mathbb Z^2\setminus\{(0,0)\}}
    \left[
    \frac{1}{(z-m\omega_1-n\omega_2)^2}
    -\frac{1}{(m\omega_1+n\omega_2)^2}
    \right].
\end{equation}
More details can be found in \cite{FaIaMa-17}.

\begin{figure}[ht!]
    \centering
    \begin{tikzpicture}[
    font=\small,
    line cap=round, line join=round,
    axis/.style={draw=black!70, line width=.45pt, -{Stealth[length=2mm,width=1.3mm]}},
    boundary/.style={draw=blue!70!black, line width=.9pt},
    dashed boundary/.style={boundary, dash pattern=on 3pt off 2pt},
    domain fill/.style={fill=blue!8},
    mapping/.style={draw=black, line width=.65pt, -{Stealth[length=2.5mm,width=1.6mm]}},
    point/.style={circle, fill=black, inner sep=1.65pt, outer sep=0pt},
    declare function={
       yy(\t)=2*(1+cos(140))*(1-cos(180*\t));
       xx(\t)=1.5*yy(\t)-.25*yy(\t)^2;
       hh(\t)=.25*sqrt(max(0,yy(\t)*(4+4*cos(140)-yy(\t))*
                  (4+4*cos(100)-yy(\t))*(4+4*cos(20)-yy(\t))));
    }
]

\begin{scope}[shift={(.88,0)},x=2.42cm,y=2.42cm]
    \clip (-.4,-.73) rectangle (1.6,.73);
    \path[domain fill]
        plot[variable=\t,domain=0:1,samples=101,smooth] ({xx(\t)},{hh(\t)})
        -- plot[variable=\t,domain=1:0,samples=101,smooth] ({xx(\t)},{-hh(\t)})
        -- cycle;
    \draw[axis] (-.35,0) -- (1.55,0);
    \draw[axis] (0,-.72) -- (0,.72);
    \draw[boundary]
        plot[variable=\t,domain=0:1,samples=101,smooth] ({xx(\t)},{hh(\t)})
        -- plot[variable=\t,domain=1:0,samples=101,smooth] ({xx(\t)},{-hh(\t)})
        -- cycle;
    \node[point] at (0,0) {};
    \node[point] at (.3866592015,0) {};
    \node[point] at (.9076037345,0) {};
    \node[point] at (1.1847925309,0) {};
    \node[above=3pt,anchor=south east,inner sep=1pt] at (0,0) {$X(y_1)$};
    \node[above=3pt,inner sep=1pt] at (.3866592015,0) {$x_1$};
    \node[above=3pt,inner sep=1pt] at (.9076037345,0) {$x_2$};
    \node[anchor=south west,inner sep=1pt,yshift=3pt] at (1.1847925309,0) {$X(y_2)$};
\end{scope}

\draw[mapping] (4.85,0) -- (5.8,0);

\begin{scope}[shift={(6.1,-1.30)},x=.623cm,y=.623cm]
    \path[domain fill] (2.8973410615,0) rectangle (3.863121415,4.174479833);
    \draw[axis] (-.53,0) -- (6.05,0);
    \draw[axis] (0,-.53) -- (0,4.65);
    \draw[dashed boundary] (3.863121415,0) -- (2.8973410615,0)
        -- (2.8973410615,4.174479833) -- (3.863121415,4.174479833);
    \draw[boundary] (3.863121415,0) -- (3.863121415,4.174479833);
    \foreach \a in {2.8973410615,3.863121415}
        \foreach \b in {0,2.0872399165,4.174479833}
            \node[point] at (\a,\b) {};
\end{scope}

\draw[mapping] (9.8,0) -- (10.9,0);

\begin{scope}[shift={(12.22,0)},x=.70cm,y=.70cm]
    \clip (-1.655,-2.49) rectangle (3.025,2.49);
    \path[domain fill] (-1.655,-2.49) rectangle (3.025,2.49);
    \draw[axis] (-1.64,0) -- (3.01,0);
    \draw[axis] (0,-2.48) -- (0,2.48);
    \draw[boundary,line width=1.8pt] (-.857992654,0) -- (1.76361979,0);
    \node[point] at (-.857992654,0) {};
    \node[point] at (1.76361979,0) {};
\end{scope}
\end{tikzpicture}
    \caption{Construction of the conformal gluing function $w$ for the drifted tandem model with $p_{-1,1}=1/3$, $p_{1,0}=1/2$ and $p_{0,-1}=1/6$: $\wp_{1,2}^{-1}\circ  g(x)$ with a suitable choice of branch maps conformally the domain $\mathcal{D}_{\mathcal{M}}$ (left) onto a rectangle (middle); the boundary curve $\mathcal{M}$ is mapped one-to-one onto the right edge of the rectangle. $\wp_{1,3}(\omega - \omega_2/2)$ maps conformally the rectangle to the slit plane (right); The right edge is mapped two-to-one onto the slit.}
    \label{fig:conformal gluing function}
\end{figure}
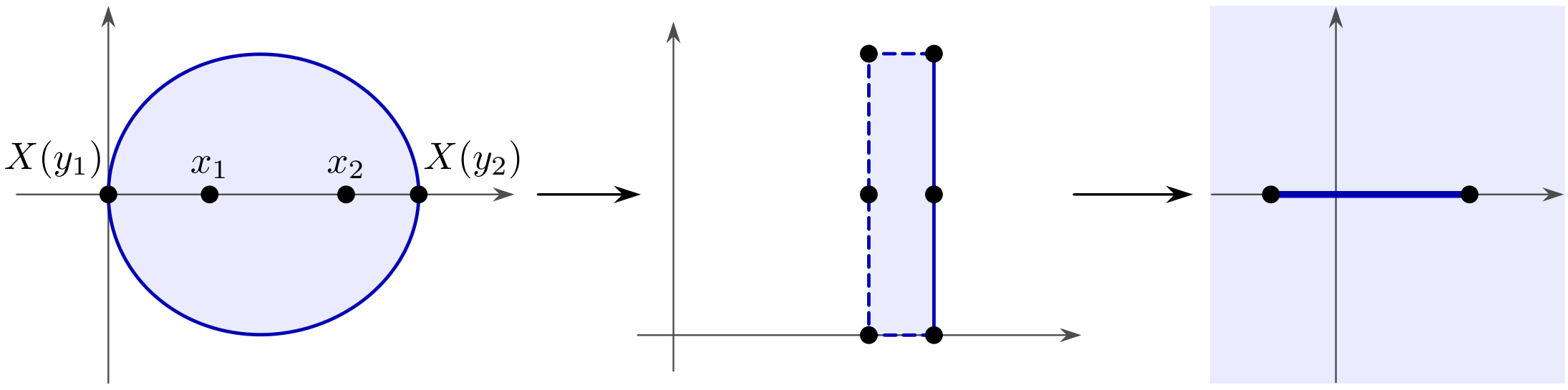

\begin{figure}[ht!]
\begin{center}
\begin{tikzpicture}[scale=0.80, every node/.style={font=\large}]

\def\W{12}      
\def\H{6}       
\def\ymid{3}    

\def\xa{0}      
\def\xb{2.4}    
\def\xc{5.9}    
\def\xd{8.3}    
\def\xe{12}     

\fill[blue!7] (\xc,0) rectangle (\xd,\H);
\fill[blue!60!black]
  ({(\xc+\xd)/2},\ymid) circle (4pt);

\node[above=4pt]
  at ({(\xc+\xd)/2},\ymid) {$1$};
\draw[thick] (\xa,0) rectangle (\W,\H);

\draw[thin] (\xb,0) -- (\xb,\H);
\draw[thin] (\xc,0) -- (\xc,\H);
\draw[thin] (\xd,0) -- (\xd,\H);

\draw[thin] (\xa,\ymid) -- (\W,\ymid);

\fill[blue!60!black] (\xa,\ymid) circle (4pt);
\fill[blue!60!black] (\xb,\ymid) circle (4pt);
\fill[blue!60!black] (\xc,\ymid) circle (4pt);
\fill[blue!60!black] (\xd,\ymid) circle (4pt);

\fill[blue!60!black] (\xa,0) circle (4pt);
\fill[blue!60!black] (\xb,0) circle (4pt);
\fill[blue!60!black] (\xc,0) circle (4pt);
\fill[blue!60!black] (\xd,0) circle (4pt);

\node[above right=1pt] at (\xa,\ymid) {$x_3$};
\node[above right=1pt] at (\xb,\ymid) {$X(y_3)$};
\node[above right=1pt] at (\xc,\ymid) {$x_2$};
\node[above right=1pt] at (\xd,\ymid) {$X(y_2)$};

\node[below right=1pt] at (\xa,0) {$x_4$};
\node[below right=1pt] at (\xb,0) {$X(y_4)$};
\node[below right=1pt] at (\xc,0) {$x_1$};
\node[below right=1pt] at (\xd,0) {$X(y_1)$};


\draw[-{Latex[length=3mm]},-{Latex[length=3mm]},thin]
(\xa,\H+0.35) -- (\W,\H+0.35);
\node[above] at ({(\xa+\W)/2},\H+0.35) {$\omega_2$};

\draw[-{Latex[length=3mm]},-{Latex[length=3mm]},thin]
(\xa-0.32,0) -- (\xa-0.32,\H);
\node[left] at (\xa-0.32,\ymid) {$\omega_1$};

\draw[-{Latex[length=3mm]},-{Latex[length=3mm]},thin]
(\xa,-0.55) -- (\xb,-0.55);
\node[below] at ({(\xa+\xb)/2},-0.55) {$\omega_3/2$};

\draw[-{Latex[length=3mm]},-{Latex[length=3mm]},thin]
(\xc,-0.55) -- (\xd,-0.55);
\node[below] at ({(\xc+\xd)/2},-0.55) {$\omega_3/2$};

\draw[-{Latex[length=3mm]},-{Latex[length=3mm]},thin]
(\xc,{\ymid -0.3}) -- ({(\xc+\xd)/2},{\ymid -0.3});
\node[below] at ({(3*\xc+\xd)/4},{\ymid -0.4}) {$\omega_4/2$};

\end{tikzpicture}
\end{center}
\caption{Location of various points on the fundamental rectangle.}
\label{fig:uniformization-rectangle}
\end{figure}
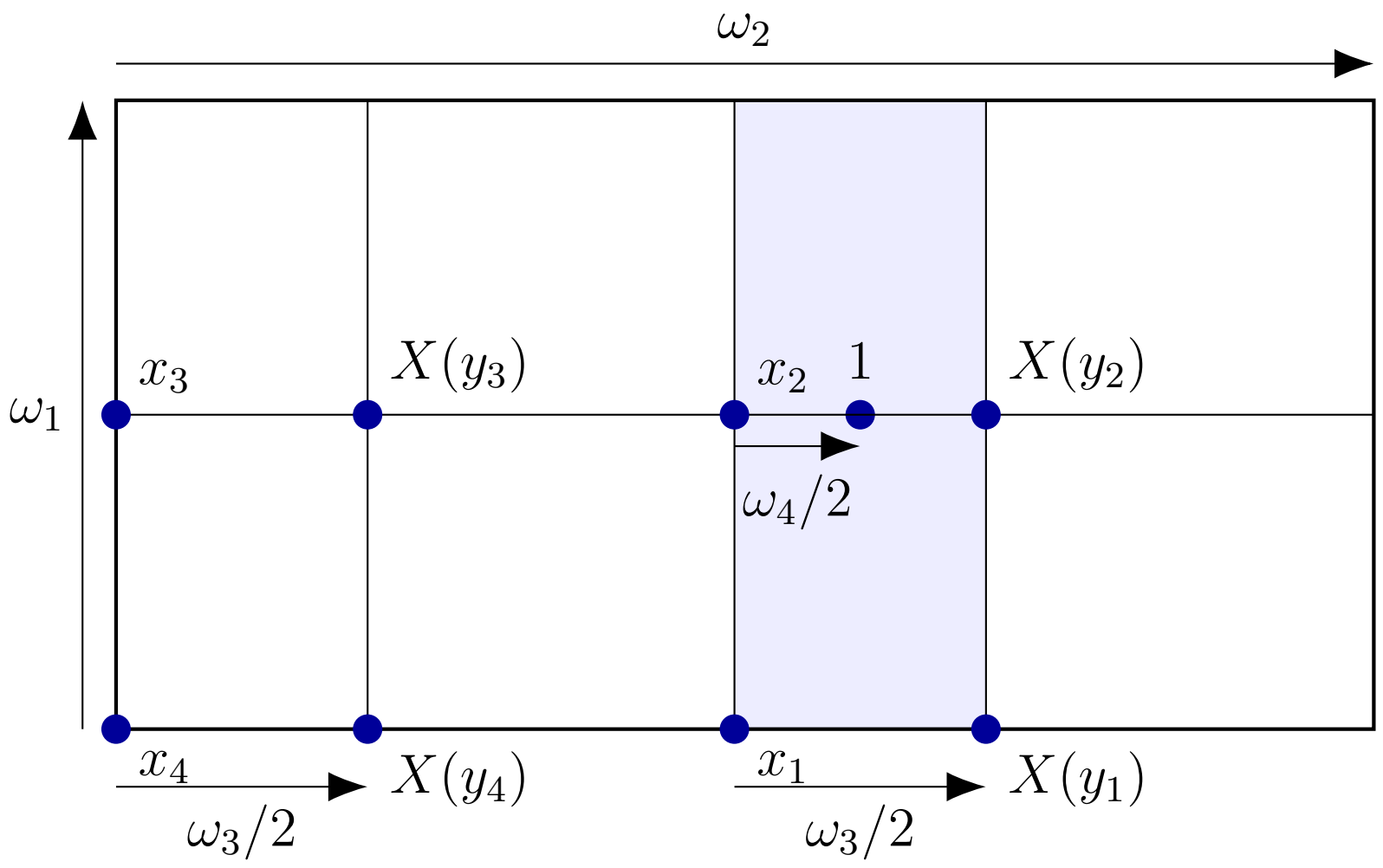

The elliptic uniformization above
yields an explicit expression 
 for the conformal gluing function $w$ in terms of elliptic functions, see \cite{FaIaMa-17}.
By the invariance under M\"obius transformations discussed in Remark~\ref{rem:invariant under Mobius transform}, we adopt the following normalization, already considered in \cite{FaRa-11}:
\begin{equation}
\label{eq:CGF}
    w(x)=\wp_{1,3}\left(
    \wp_{1,2}^{-1}\circ g(x)-\frac{\omega_2}{2}
    \right),
\end{equation}
where $\wp_{1,3}$ denotes the Weierstrass elliptic
function \eqref{eq:def_wp} with periods $\omega_1$ and $\omega_3$ (instead of $\omega_1$ and $\omega_2$ in \eqref{eq:def_wp}).
The periods $\omega_1$, $\omega_2$, $\omega_3$, together with the quantity $\omega_4$, are given by
\begin{equation}\label{eq:omega_ell}
\left\{
\begin{array}{>{\displaystyle}l>{\displaystyle\smallskip}l}
   \omega_1
    =i\int_{x_1}^{x_2}
      \frac{dx}{\sqrt{-\delta(x)}},  &  \omega_2
    =\int_{x_2}^{x_3}
      \frac{dx}{\sqrt{\delta(x)}},\\
    \omega_3
    =\int_{X(y_1)}^{x_1}
      \frac{dx}{\sqrt{\delta(x)}}=\int_{x_2}^{X(y_2)}
      \frac{dx}{\sqrt{\delta(x)}},\quad & \omega_4 =
    \int_{x_2}^{1}
    \frac{dx}{\sqrt{\delta(x)}}.
\end{array}\right.
\end{equation}
Recall that $\delta$ is the discriminant polynomial defined in \eqref{def_d}. Under the map $g^{-1}\circ\wp_{1,2}$, we have the following correspondences:
\begin{equation*}
\begin{array}{
c@{\;\mapsto\;}l@{\quad}
c@{\;\mapsto\;}l@{\quad}
c@{\;\mapsto\;}l@{\quad}
c@{\;\mapsto\;}l}
\tfrac{\omega_2}{2} & x_1,
& \tfrac{\omega_1+\omega_2}{2} & x_2,
& \tfrac{\omega_1+2\omega_2}{2} & x_3,
& \omega_2 & x_4, \\[3mm]
\tfrac{\omega_2+\omega_3}{2} & X(y_1),
& \tfrac{\omega_1+\omega_2+\omega_3}{2} & X(y_2),
& \tfrac{\omega_1+\omega_3}{2} & X(y_3),
& \tfrac{\omega_3}{2} & X(y_4).
\end{array}
\end{equation*}
The interval $[x_2,X(y_2)]$ parametrizes the positive minimal harmonic functions introduced above. The position of $1$
in its interior is encoded by the parameter $\omega_4$
defined in \eqref{eq:omega_ell}, through the correspondence
\begin{equation*}
    \frac{\omega_1+\omega_2+\omega_4}{2}
    \mapsto 1,
    \qquad 0<\omega_4<\omega_3<\omega_2.
\end{equation*}
(The inequality $\omega_4<\omega_3$ will be proved in Lemma~\ref{lem:c3}.) These correspondences are illustrated in
Figure~\ref{fig:uniformization-rectangle}.

\subsection{Harmonic functions and normalization}
\label{subsec:harmonic_normalization}

In this subsection, we recall the harmonic functions for Brownian motion and the random walk appearing in our asymptotic formulas and fix their normalizations.
Let $d\geq2$ and $C\subset\mathbb R^d$ be a normal cone in the sense of \cite{GaRa-14}, and write
$\Theta=C\cap\mathbb S^{d-1}$. Let $\lambda_1$ and $\varphi_1>0$ denote the principal Dirichlet eigenvalue
and a corresponding eigenfunction of
$-\Delta_{\mathbb S^{d-1}}$ on $\Theta$. Following
the normalization used in \cite{BaSm-97,DeWa-15},
we require
\[
\int_\Theta \varphi_1(\omega)^2\,d\omega=1,
\]
and define
\begin{equation}
\label{eq:brownian-p-u}
p=\sqrt{\lambda_1+\left(\frac d2-1\right)^2}
  -\left(\frac d2-1\right)
\qquad\text{and}\qquad 
u(x)=|x|^p\varphi_1\left(\frac{x}{|x|}\right).
\end{equation}
The function $u$, called the \emph{r\'eduite} of $C$,
is positive and harmonic for standard Brownian motion in $C$, and vanishes on $\partial C$. It is homogeneous of degree $p$, that is, $u(\lambda x)=\lambda^p u(x)$ for all $\lambda>0$.

We now specialize this construction to the limiting zero-drift random walk in the quarter plane, whose covariance
matrix is
\begin{equation}
\label{eq:def_sigma}
\Sigma=
\sum_{k,\ell}p_{k,\ell}(0)
\begin{pmatrix}
k^2 & k\ell\\
k\ell & \ell^2
\end{pmatrix}
=
\begin{pmatrix}
\sigma_1^2 & \sigma_{12}\\
\sigma_{12} & \sigma_2^2
\end{pmatrix}.
\end{equation}
Assumption~\ref{hyp2-jumps} ensures that $\Sigma$ is
positive definite. Set
\begin{equation}
\label{eq:def_theta}
\theta=\arccos\left(
-\frac{\sigma_{12}}{\sigma_1\sigma_2}
\right)\in(0,\pi)
\end{equation}
and consider the linear transformation
$
A=\frac{1}{\sqrt{\det\Sigma}}
\left(\begin{smallmatrix}
\sigma_2 & \sigma_1\cos\theta\\
0 & \sigma_1\sin\theta
\end{smallmatrix}\right)$.
A direct computation gives $A\Sigma A^\top=I_2$. In complex notation, this real-linear transformation is written as
\begin{equation}
\label{eq:linear_mapT}
T(x+iy)=
\frac{x\sigma_2+y\sigma_1\cos\theta
      +iy\sigma_1\sin\theta}{\sqrt{\det\Sigma}}.
\end{equation}
It maps the positive quadrant onto the wedge
$\mathcal C_\theta
=\{re^{i\phi}:r>0,\ 0<\phi<\theta\}$,
for which, the preceding spectral construction gives $p=\pi/\theta$ and
$\varphi_1(\phi)=\sqrt{2/\theta}\sin(p\phi)$. 

In order to compute the harmonic function $h$ in the quadrant, we compose the r\'eduite of $\mathcal{C}_\theta$ with $T$,
and, in this way, obtain 
\begin{equation}
\label{eq:normalized_brownian_harmonic}
h(x,y)=\sqrt{\frac2\theta}\,
\operatorname{Im}\left(T(x+iy)^p\right).
\end{equation}
The identity $A\Sigma A^\top=I_2$ shows that $h$ is harmonic with respect to the generator $\frac12\left(
\sigma_1^2\partial_{xx}
+2\sigma_{12}\partial_{xy}
+\sigma_2^2\partial_{yy}
\right)$.
The function $h$ is thus positive in the quadrant, vanishes on its boundary, and is homogeneous of degree $p$.

Finally, let $V$ denote the positive harmonic function
of the limiting zero-drift walk killed upon leaving
$\mathbb N^2$. Under our assumptions, it is unique
up to a positive multiplicative constant; see \cite{Du-22}. Extending $V$ by zero outside $\mathbb N^2$, its harmonicity reads
\[
V(i,j)=\sum_{k,\ell}p_{k,\ell}(0)V(i+k,j+\ell),
\qquad i,j\geq1.
\]
Thanks to \cite[Lem.~13(a)]{DeWa-15}, we fix its normalization by requiring that,
for every fixed $x,y>0$, as $r\to\infty$,
\begin{equation}
\label{eq:V_normalization}
V(\lfloor rx\rfloor,\lfloor ry\rfloor)
\sim h(rx,ry)=r^p h(x,y).
\end{equation}

\section{Asymptotic analysis and proof of the main theorem}
\label{sec:vanishing_drift}

We study the asymptotics of the kernel and conformal mapping
as the drift parameter $t$ tends to zero.
We successively analyze the branch points (Section~\ref{sec:branch_points}),
periods (Section~\ref{sec:periods}), conformal gluing function
(Section~\ref{sec:CGF_asymp}), prefactor $\alpha$
(Section~\ref{sec:alpha}), and harmonic generating functions
(Section~\ref{sec:arm_harm}), then prove Theorem~\ref{thm:main}
in Section~\ref{sec:proof_main}.

The ellipse
\begin{equation}
\label{eq:limiting_ellipse}
\mathcal E=
\left\{
z\in\mathbb R^2:
\frac12 z^\top\Sigma z=m^\top z
\right\}
\end{equation}
arises from the rescaled kernel. Its geometry will play an important role in interpreting
several asymptotic constants;
see Figure~\ref{fig:ellipse-constants-gb}.

\subsection{Asymptotics of the branch points and relatives}
\label{sec:branch_points}

\begin{figure}[ht!]
\centering
\begin{tikzpicture}[scale=0.55, >=Stealth]

\pgfmathsetmacro{\sfive}{sqrt(5)}
\pgfmathsetmacro{\sten}{sqrt(10)}

\coordinate (Q) at (4,6);

\coordinate (PL) at ({4-2*\sfive},{6-2*\sfive});   
\coordinate (PR) at ({4+2*\sfive},{6+2*\sfive});   
\coordinate (PB) at ({4-\sten},{6-2*\sten});       
\coordinate (PT) at ({4+\sten},{6+2*\sten});       

\coordinate (PLx) at ({4-2*\sfive},0);
\coordinate (PRx) at ({4+2*\sfive},0);
\coordinate (PBx) at ({4-\sten},0);
\coordinate (PBy) at (0,{6-2*\sten});
\coordinate (PTy) at (0,{6+2*\sten});

\fill[blue!8]
plot[domain=0:360,samples=300,smooth,variable=\t]
({4+2*\sfive*cos(\t)},{6+2*\sfive*(cos(\t)+sin(\t))})
-- cycle;

\draw[->] (-2.3,0) -- (10.9,0) node[below right] {$u$};
\draw[->] (0,-1.8) -- (0,13.9) node[above left] {$v$};

\draw[blue!70!black,thick]
plot[domain=0:360,samples=300,smooth,variable=\t]
({4+2*\sfive*cos(\t)},{6+2*\sfive*(cos(\t)+sin(\t))});

\draw[dashed,gray] (PL) -- (PLx);
\draw[dashed,gray] (PR) -- (PRx);
\draw[dashed,gray] (PB) -- (PBx);
\draw[dashed,gray] (PB) -- (PBy);
\draw[dashed,gray] (PT) -- (PTy);

\draw[red!80!black,<->,line width=1pt]
($(PL)+(0,-0.8)$) -- ($(PL)+(0,0.8)$);

\draw[red!80!black,<->,line width=1pt]
($(PR)+(0,-0.8)$) -- ($(PR)+(0,0.8)$);

\draw[teal!70!black,<->,line width=1pt]
($(PB)+(-0.8,0)$) -- ($(PB)+(0.8,0)$);

\draw[teal!70!black,<->,line width=1pt]
($(PT)+(-0.8,0)$) -- ($(PT)+(0.8,0)$);

\fill[blue!70!black] (Q) circle (2.8pt);
\node[above right=2pt] at (Q) {$q=\Sigma^{-1}m$};

\fill[black] (PL) circle (2.4pt);
\fill[black] (PR) circle (2.4pt);
\fill[black] (PB) circle (2.4pt);
\fill[black] (PT) circle (2.4pt);

\node[above left=2pt] at (PL) {$P_L$};
\node[above right=2pt] at (PR) {$P_R$};
\node[below right=2pt] at (PB) {$P_B$};
\node[above right=2pt] at (PT) {$P_T$};

\fill[black] (PLx) circle (2pt);
\fill[black] (PRx) circle (2pt);
\fill[black] (PBx) circle (2pt);
\fill[black] (PBy) circle (2pt);
\fill[black] (PTy) circle (2pt);

\node[above=2pt,xshift=-11pt] at (PLx) {$-c_1$};

\node[above=2pt,xshift=6pt] at (PBx) {$c_3$};

\node[below=4pt] at (PRx) {$c_2$};

\node[left=1pt,yshift=-2pt] at (PBy) {$-\widetilde c_1$};
\node[left=1pt] at (PTy) {$\widetilde c_2$};

\end{tikzpicture}
\caption{Geometric interpretation of the constants
$c_1,c_2,\widetilde c_1,\widetilde c_2,c_3$ in \eqref{eq:constants}
for the centered Gouyou--Beauchamps model (cf.\ Section~\ref{subsec:example_gouyou} for a proper definition), with direction $m=(1,1)$.
The center of the ellipse is the point $q=\Sigma^{-1}m$.
The points $P_L$ and $P_R$ are the two points of $\mathcal E$
with vertical tangent; their abscissas are $-c_1$ and $c_2$.
The points $P_B$ and $P_T$ are the two points of $\mathcal E$
with horizontal tangent; their ordinates are
$-\widetilde c_1$ and $\widetilde c_2$.
Finally, $c_3$ is the abscissa of the lowest point $P_B$.}
\label{fig:ellipse-constants-gb}
\end{figure}
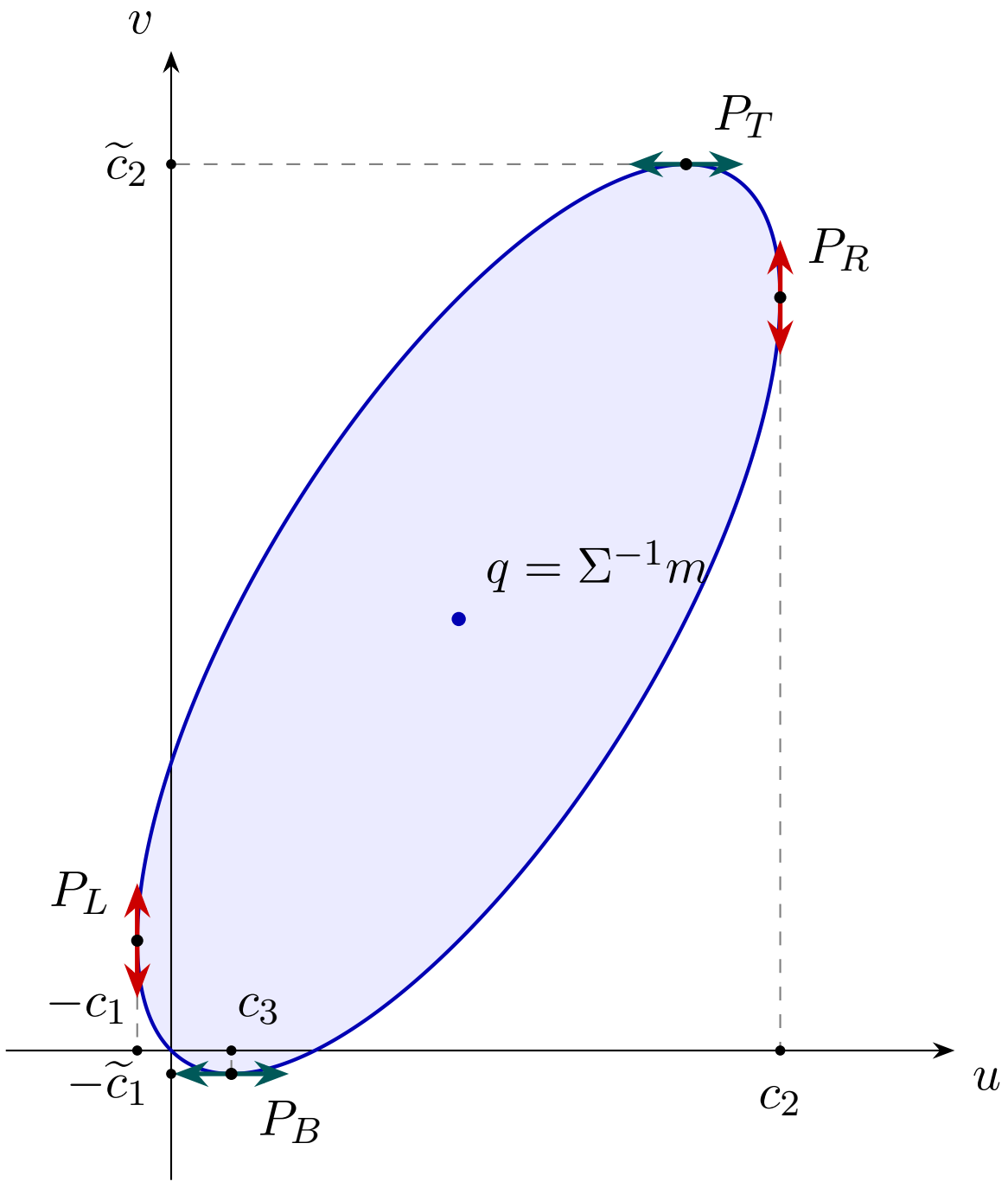

While it is clear that the branch points $x_2,x_3,y_2,y_3$,
as well as $X(y_2)$, all converge
to $1$ as $t\to0$,
our goal in this subsection is to determine their rates of
convergence. To this end, we introduce the following five positive constants:
    \begin{equation}
    \label{eq:constants}
    \left\{
        \begin{array}{>{\displaystyle\smallskip}l}
        c_1  = 
        \frac{ - m_1 \sigma_2^2 + m_2 \sigma_{12}   + \sqrt{ (m_1 \sigma_2^2 - m_2 \sigma_{12})^2  + m_2^2 ( \sigma_1^2\sigma_2^2 - \sigma_{12}^2 )    }    }{  \sigma_1^2\sigma_2^2 - \sigma_{12}^2   },\\
        c_2 = \frac{  m_1 \sigma_2^2 - m_2 \sigma_{12} + \sqrt{ \bigl( m_1 \sigma_2^2 - m_2 \sigma_{12} \bigr)^2 + m_2^2 \bigl(\sigma_1^2\sigma_2^2 - \sigma_{12}^2 \bigr) } }{ \sigma_1^2\sigma_2^2 - \sigma_{12}^2 } , \\
        \widetilde{c}_1  = 
        \frac{ - m_2 \sigma_1^2 + m_1 \sigma_{12}   + \sqrt{ (m_2 \sigma_1^2 - m_1 \sigma_{12})^2  + m_1^2 ( \sigma_1^2\sigma_2^2 - \sigma_{12}^2 )    }    }{  \sigma_1^2\sigma_2^2 - \sigma_{12}^2   },\\
        \widetilde{c}_2 = \frac{  m_2 \sigma_1^2 - m_1 \sigma_{12} + \sqrt{ \bigl( m_2 \sigma_1^2 - m_1 \sigma_{12} \bigr)^2 + m_1^2 \bigl(\sigma_1^2\sigma_2^2 - \sigma_{12}^2 \bigr) } }{ \sigma_1^2\sigma_2^2 - \sigma_{12}^2 } ,\\
        c_3 = \frac{ m_1 + \sigma_{12} \widetilde{c}_1 }{\sigma_1^2}.
        \end{array}\right.
    \end{equation}
These constants admit a natural geometric interpretation
in terms of the limiting ellipse $\mathcal E$ introduced
in \eqref{eq:limiting_ellipse}, as illustrated in
Figure~\ref{fig:ellipse-constants-gb}. 

\begin{lemma}
\label{lem:c1_c2}
    As $t\to 0$, we have
\[
\begin{aligned}
x_2 &= 1 - c_1 t + o(t),             &\qquad x_3 &= 1 + c_2 t + o(t), \\
y_2 &= 1 - \widetilde{c}_1 t + o(t), &\qquad y_3 &= 1 + \widetilde{c}_2 t + o(t).
\end{aligned}
\]
\end{lemma}

\begin{lemma}
\label{lem:c3}
For all $t>0$ sufficiently small, we have $1<X(y_2)< x_3$. Moreover, as $t\to0$, $X(y_2)=1+c_3t+o(t)$,
where the constant $c_3$ lies in $(0,c_2)$.
\end{lemma}

\begin{remark}
By some algebraic manipulations, the constant $c_3$ in \eqref{eq:constants} can be expressed by $c_1$ and $c_2$ as
\begin{equation*}
    c_3 = c_2\sin^2\left(\frac{\theta}{2}\right) - c_1\cos^2\left(\frac{\theta}{2}\right).
\end{equation*}
As $t\to0$, the relative position of $X(y_2)$
within the interval $[x_2,x_3]$ converges to
\begin{equation}
\label{eq:simple_ratio}
\frac{X(y_2)-x_2}{x_3-x_2}
\rightarrow
\frac{c_1+c_3}{c_1+c_2}=\frac12\left(1+\frac{\sigma_{12}}{\sigma_1\sigma_2}\right)
=\sin^2\left(\frac{\theta}{2}\right).
\end{equation}
This limiting ratio is independent of the drift
direction $(m_1,m_2)$ and depends only on $\theta$.
\end{remark}



\begin{proof}[Proof of Lemma~\ref{lem:c1_c2}]
Throughout the proof, we write the discriminant $\delta(x)$ defined in \eqref{def_d} as $\delta(x,t)$ to emphasize its dependence on $t$. Since $\delta(1,0)=\delta_x(1,0)=\delta_t(1,0)=0$, a second-order Taylor expansion gives, as $t\to 0$,
\begin{equation*}
    \frac{\delta(1+ut,t)}{t^2}
=
\frac{\delta_{xx}(1,0)}{2} u^2
+\delta_{xt}(1,0)u
+\frac{\delta_{tt}(1,0)}{2}+o(1).
\end{equation*}
The coefficients can be
explicitly written as
\begin{equation*}
    \frac{\delta_{xx}(1,0)}{2}
=\sigma_{12}^2-\sigma_1^2\sigma_2^2<0,\quad
\frac{\delta_{xt}(1,0)}{2}
=m_1\sigma_2^2-m_2\sigma_{12},\quad
\frac{\delta_{tt}(1,0)}{2}
=m_2^2>0.
\end{equation*}
Consequently, the limiting quadratic equation
\[
\frac12\delta_{xx}(1,0)u^2
+\delta_{xt}(1,0)u
+\frac12\delta_{tt}(1,0)=0
\]
has two distinct roots of opposite signs, namely
$-c_1<0$ and $c_2>0$.
Since these roots are simple, the two corresponding
zeros of $\delta(x,t)$ satisfy
\[
\frac{x_2-1}{t}\rightarrow-c_1
\qquad\text{and} \qquad 
\frac{x_3-1}{t}\rightarrow c_2.
\]
The asymptotics of $y_2$ and $y_3$ follow by a similar argument.
\end{proof}

\begin{proof}[Proof of Lemma~\ref{lem:c3}]
The upper bound $X(y_2)<x_3$ follows from \cite[Thm.~5.3.3]{FaIaMa-17}. We now prove that $X(y_2)>1$. Notice that neither $X_0(y)$ nor $X_1(y)$ can equal $1$ for $y\in[y_2,1)$, since $L(1,y)$ has exactly two roots, namely $1$ and
\[
\frac{\sum_k p_{k,1}}{\sum_k p_{k,-1}}>1.
\]
Now suppose $X(y_2)<1$. Since $L(x,1)$ has two
distinct roots, namely $1$ and
$\frac{\sum_\ell p_{1,\ell}}{\sum_\ell p_{-1,\ell}}>1$,
we then have by construction, $X_0(1)=1$ and
$X_1(1)=\frac{\sum_\ell p_{1,\ell}}{\sum_\ell p_{-1,\ell}}$.
By continuity of $X_1$ on $[y_2,1]$, there exists
$\widehat y\in(y_2,1)$ such that $X_1(\widehat y)=1$,
a contradiction. Moreover, $X(y_2)\neq1$ by the initial
observation. Therefore, $X(y_2)>1$. 

To obtain its first-order asymptotics, recall that
\[
X(y_2)
=-\frac{\widetilde\beta(y_2,t)}
{2\widetilde\alpha(y_2,t)}.
\]
Using $y_2=1-\widetilde c_1t+o(t)$, see Lemma~\ref{lem:c1_c2}, and expanding
the right-hand side around $(y,t)=(1,0)$, we obtain
\[
\begin{aligned}
X(y_2)
&=1-\frac{
\bigl(\widetilde\beta_y(1,0)
+2\widetilde\alpha_y(1,0)\bigr)
(y_2-1)
+\bigl(\widetilde\beta_t(1,0)
+2\widetilde\alpha_t(1,0)\bigr)t
}{2\widetilde\alpha(1,0)}
+o(t)\\
&=1+\frac{m_1+\sigma_{12}\widetilde c_1}
{\sigma_1^2}\,t+o(t).
\end{aligned}
\]
This gives the claimed expression for $c_3$.
Finally, straightforward algebraic manipulations yield
$0<c_3<c_2$.
\end{proof}

\begin{proof}[Proof of the geometric interpretation of $c_1$, $c_2$, and $c_3$ illustrated in Figure~\ref{fig:ellipse-constants-gb}]
Completing the square in \eqref{eq:limiting_ellipse}, we rewrite the equation of
$\mathcal E$ as
\[
(z-q)^\top\Sigma(z-q)=m^\top\Sigma^{-1}m,
\]
with $q=\Sigma^{-1}m$. Thus, $\mathcal E$ is an ellipse centered at $q$.
By Cauchy--Schwarz inequality, the extrema of its
two coordinates are respectively
\[
q_1\mp
\sqrt{(\Sigma^{-1})_{11}\,m^\top\Sigma^{-1}m}\qquad\text{and}\qquad 
q_2\mp
\sqrt{(\Sigma^{-1})_{22}\,m^\top\Sigma^{-1}m}.
\]
Using the expressions of the constants in \eqref{eq:constants}, these values
are precisely $-c_1,c_2$ and
$-\widetilde c_1,\widetilde c_2$, respectively.

Finally, at the lowest point of the ellipse, the
tangent is horizontal, so that
$\sigma_1^2u+\sigma_{12}v=m_1$.
Substituting $v=-\widetilde c_1$ yields
\[
u=\frac{m_1+\sigma_{12}\widetilde c_1}
{\sigma_1^2}=c_3,
\]
which completes the proof.
\end{proof}

\begin{remark}[Further geometric interpretation]
We can relate the drift direction $(m_1,m_2)$ to the constants $c_1$ and $c_2$, via the linear map $T$ in \eqref{eq:linear_mapT}. More precisely, we have
\begin{equation*}
T(m_1+im_2)
=\frac{\sqrt{\det\Sigma}}{2\sigma_2}
  (\sqrt{c_2}+i\sqrt{c_1})^2,\quad
  T(m_1+im_2)e^{i(\pi-\theta)}
=\frac{\sqrt{\det\Sigma}}{2\sigma_1}
  (\sqrt{\widetilde c_1}+i\sqrt{\widetilde c_2})^2.
\end{equation*}
The point
$Q=\bigl(2T(m_1+im_2)/\sqrt{\det\Sigma}\bigr)^{1/2}$
(principal square root) lies in $\mathcal C_{\theta/2}$.
Its distances to the lower and upper sides are respectively
$\sqrt{c_1/\sigma_2}$ and $\sqrt{\widetilde c_1/\sigma_1}$,
while the distances from the origin to its orthogonal
projections are $\sqrt{c_2/\sigma_2}$ and
$\sqrt{\widetilde c_2/\sigma_1}$.
\end{remark}

Together with \eqref{eq:normalized_brownian_harmonic}, the first identity above gives the following expression for $h$,
used to identify the prefactor in the proof of
Theorem~\ref{thm:main}:
\begin{equation}
\label{eq:h-drift-direction}
h(m_1,m_2)
=\sqrt{\frac{2}{\theta}}
\left(\frac{\sqrt{\det\Sigma}}{2\sigma_2}\right)^{\pi/\theta}
(c_1+c_2)^{\pi/\theta}
\sin\left(
\frac{2\pi}{\theta}\arcsin\sqrt{\frac{c_1}{c_1+c_2}}
\right).
\end{equation}

    

\subsection{Asymptotics of the periods}
\label{sec:periods}
We derive the asymptotics of the four periods $\omega_1,\ldots,\omega_4$
defined in \eqref{eq:omega_ell} as $t\to0$. Introduce the complementary
elliptic modulus $k'>0$ by
\begin{equation}\label{eq:k'}
 k'^2=
 \begin{cases}
  \displaystyle\frac{(x_4-x_1)(x_3-x_2)}{(x_3-x_1)(x_4-x_2)},
    & x_4\neq\infty,\\[2mm]
  \displaystyle\frac{x_3-x_2}{x_3-x_1},
    & x_4=\infty.
 \end{cases}
\end{equation}
The branch-point asymptotics from Section~\ref{sec:branch_points} give
$k'\to0$ as $t\to0$. In this limit, elliptic functions with modulus $k'$
degenerate to trigonometric functions.

\begin{lemma}\label{lem:omega asymptotics}
    As $t\to 0$, with $\Sigma$ in \eqref{eq:def_sigma}, $\theta$ in \eqref{eq:def_theta} and $c_1,c_2$ in \eqref{eq:constants}, we have
\begin{equation}\label{eq:omega asymptotics}
\left\{
\begin{aligned}
\omega_1 &\sim \frac{i \log(16/k'^2)}{\sqrt{\det\Sigma}},\\
\omega_2 &\to \alpha_2= \frac{\pi}{\sqrt{\det\Sigma}} ,\\
\omega_3 &\to \alpha_3= \frac{\theta}{\sqrt{\det\Sigma}},\\
\omega_4 &\to \alpha_4= \frac{2\arctan\sqrt{c_1/c_2}}{\sqrt{\det\Sigma}}.
\end{aligned}
\right.
\end{equation}
\end{lemma}
The limits of $\omega_2$ and $\omega_3$ have already been obtained in \cite[Eq.~(2.7)]{FaRa-11}.

\begin{proof}
With $\delta_j$ denoting the coefficients of the discriminant
$\delta$ in \eqref{def_d}, set
\[
 \Delta=
 \begin{cases}
  (x_3-x_1)(x_4-x_2)\delta_4, & x_4\ne\infty,\\
  -(x_3-x_1)\delta_3,         & x_4=\infty.
 \end{cases}
\]
As $x_2,x_3\to1$, the factorization of $\delta$ at its roots gives
$\Delta\to-\tfrac12\partial_x^2\delta(1,0)=\det\Sigma$.
By \eqref{eq:k'}, the ratio $k'^2\Delta/(x_3-x_2)$ equals
$(x_4-x_1)\delta_4$ in the quartic case and $-\delta_3$ in the cubic
case. In either case its limit is $-g'(1)$, with $g$ evaluated at
zero drift in \eqref{eq:formula_g}. Since $x_3-x_2\sim(c_1+c_2)t$,
it follows that $k'^2\sim -g'(1)(c_1+c_2)t/\det\Sigma$.

Write $k=\sqrt{1-k'^2}$ and let
\[
 F(\phi,k)=\int_0^\phi\frac{du}{\sqrt{1-k^2\sin^2u}},
 \qquad K(k)=F(\pi/2,k).
\]
For $x\in(x_2,x_3)$, put
\[
 \phi(x)=\arcsin\sqrt{
 \frac{(x_3-x_1)(x-x_2)}{(x_3-x_2)(x-x_1)}}.
\]
A change of variables in \eqref{eq:omega_ell} gives
\[
 \frac{\sqrt{\Delta}}{2}(\omega_1,\omega_2,\omega_3,\omega_4)
 =
 \bigl(iK(k),\,K(k'),\,F(\phi(X(y_2)),k'),\,F(\phi(1),k')\bigr).
\]
By the branch-point asymptotics of Section~\ref{sec:branch_points},
\[
 \phi(X(y_2))\to\arcsin\sqrt{\frac{c_1+c_3}{c_1+c_2}}
 =\frac{\theta}{2},
 \qquad
 \phi(1)\to\arcsin\sqrt{\frac{c_1}{c_1+c_2}}
 =\arctan\sqrt{\frac{c_1}{c_2}}.
\]
As $k'\to0$, we have $2K(k)\sim\log(16/k'^2)$ and
$F(\phi,k')\to\phi_0$ whenever $\phi\to\phi_0$.
Together with $\Delta\to\det\Sigma$, these limits give
\eqref{eq:omega asymptotics}.
\end{proof}

\subsection{Asymptotics of the conformal gluing function}
\label{sec:CGF_asymp}

We first determine the asymptotics of the nome of $\wp_{1,3}$,
\begin{equation}
\label{eq:q}
    q=\exp(i\pi\omega_1/\omega_3).
\end{equation}
As shown in Lemma~\ref{lem:nome_asymptotics} below, the nome $q$ is the first quantity in our analysis whose asymptotics
involves a generally non-integer power of $t$. The exponent $\pi/\theta$
that emerges here will ultimately govern the survival-probability
asymptotics in Theorem~\ref{thm:main}.

\begin{lemma}\label{lem:nome_asymptotics}
As $t\to0$, with $p=\pi/\theta$, we have
\[
    q\sim\left(\frac{k'^2}{16}\right)^p.
\]
\end{lemma}

\begin{proof}Since $q=q_0^{\,\omega_2/\omega_3}$ with $q_0=\exp(i\pi\omega_1/\omega_2)\to0$,
the convergence $\omega_2/\omega_3\to p$ from
Lemma~\ref{lem:omega asymptotics} is not sufficient: indeed
$q/q_0^p=\exp\bigl((\omega_2/\omega_3-p)\log q_0\bigr)$, and $\log q_0$
diverges like $\log t$. We therefore need a rate
$\omega_2/\omega_3=p+o(1/|\log t|)$, which is why the estimates below
are made uniform; we actually first show $\omega_2/\omega_3=p+O(t)$.

Write $m(t)=\vec d(t)/t$. Refining the argument of Lemma~\ref{lem:c1_c2}, we obtain that uniformly for bounded $u$, 
\[
 \frac{\delta(1+tu,t)}{t^2}
 =-\det\Sigma\,u^2
  +2\bigl(\sigma_2^2m_1(t)-\sigma_{12}m_2(t)\bigr)u
  +m_2(t)^2+O(t).
\]
The leading quadratic has two uniformly separated simple roots.
Thus the branch-point expansions of Lemma~\ref{lem:c1_c2} have
$O(t^2)$ remainders when their coefficients are evaluated at $m(t)$,
using the analogous expansion of $\widetilde\delta$ for $y_2,y_3$.
The same precision then follows for $X(y_2)$ from the double-root
formula in the proof of Lemma~\ref{lem:c3}. Hence \eqref{eq:simple_ratio}
gives
\[
 \frac{X(y_2)-x_2}{x_3-x_2}=\sin^2\left(\frac{\theta}{2}\right)+O(t).
\]
In the notation of the preceding proof, this yields
$\phi(X(y_2))=\frac{\theta}{2}+O(t)$. Since $k'^2=O(t)$ and
$F(\phi,k')=\phi+O(k'^2)$ uniformly for $0\leq\phi\leq\pi/2$,
we obtain
\[
 \frac{\omega_2}{\omega_3}
 =\frac{K(k')}{F(\phi(X(y_2)),k')}=p+O(t).
\]

Now set $q_0=\exp(i\pi\omega_1/\omega_2)$. The classical nome
expansion gives $q_0=(k'^2/16)(1+O(k'^2))$. Since $k'^2/t$
has a positive finite limit, $t\log q_0\to0$. Consequently
$q=q_0^{\,p+O(t)}\sim q_0^p$, as claimed.
\end{proof}

Let $w$ be the conformal gluing function defined in \eqref{eq:CGF}.
\begin{lemma}\label{lem:w'(1) asymptotics}
Let $\alpha_3$ and $\alpha_4$ be given in
\eqref{eq:omega asymptotics}. As $t\to0$, we have
\[
 w'(1)\sim
 \left(\frac{2\pi}{\alpha_3}\right)^3
 \sin\left(\frac{\pi\alpha_4}{\alpha_3}\right)
 \frac{q}{m_2t}.
\]
\end{lemma}

\begin{proof}
On the real arc from $x_2$ to $X(y_2)$, the uniformization
\eqref{eq:CGF} takes the form
\[
 w(x)=\wp_{1,3}\left(
   \frac{\omega_1}{2}
   +\frac12\int_{x_2}^{x}\frac{du}{\sqrt{\delta(u)}}\right).
\]
At $x=1$ the integral is $\omega_4$ by \eqref{eq:omega_ell}, so
\[
 w'(1)=\frac{1}{2\sqrt{\delta(1)}}\,
       \wp'_{1,3}\left(\frac{\omega_1+\omega_4}{2}\right).
\]
Let $s\in\mathbb R$. We evaluate the Fourier expansion
\cite[Eq.~(8.6.20)]{Lawden} of $\wp_{1,3}$, whose half-periods
are $\omega_3/2$ and $\omega_1/2$, at the point $(\omega_1+s)/2$.
There $|e^{2iz}|=q<1$, so the cosecant term is
$\operatorname{cosec}^2z=-4\sum_{n\geq1}nq^ne^{in\pi s/\omega_3}$.
Merging it with the series, using
$q^n+\frac{q^{3n}}{1-q^{2n}}=\frac{q^n}{1-q^{2n}}$, gives
\[
 \wp_{1,3}\left(\frac{\omega_1+s}{2}\right)
 =c-8\left(\frac{\pi}{\omega_3}\right)^2
  \sum_{n\geq1}\frac{nq^n}{1-q^{2n}}\cos\left(\frac{n\pi s}{\omega_3}\right)
\]
for some constant $c$. Differentiating with respect to $s$ yields
\[
 \wp'_{1,3}\left(\frac{\omega_1+s}{2}\right)
 =\frac{16\pi^3}{\omega_3^3}
   \sum_{n\geq1}\frac{n^2q^n}{1-q^{2n}}
   \sin\left(\frac{n\pi s}{\omega_3}\right).
\]
Taking $s=\omega_4$ therefore gives
\[
 w'(1)=\frac{1}{\sqrt{\delta(1)}}
 \left(\frac{2\pi}{\omega_3}\right)^3
 \left[q\sin\left(\frac{\pi\omega_4}{\omega_3}\right)+O(q^2)\right].
\]
The result follows from $\sqrt{\delta(1)}\sim m_2t$,
$\omega_3\to\alpha_3$, and
$\frac{\omega_4}{\omega_3}\to\frac{\alpha_4}{\alpha_3}\in(0,1)$.
\end{proof}

\subsection{Asymptotics of the harmonic prefactor \texorpdfstring{$\alpha$}{alpha}}
\label{sec:alpha}
The following lemma identifies the infinite survival probability among positive minimal harmonic functions and determines the asymptotic behavior, as $t\to 0$, of the multiplicative constant $\alpha$ appearing in \eqref{eq:our_result_shows}.


\begin{lemma}
\label{lem:alpha_asymptotics}
The generating function of the infinite survival probability is given by $H_1(x,y)$ in Proposition~\ref{thm:main_2_complete}. Moreover, as $t\to 0$,
\begin{equation*}
        \alpha\sim
 -\left(\frac{2\pi}{\alpha_3}\right)^3
 \sin\left(\frac{\pi\alpha_4}{\alpha_3}\right)q,
    \end{equation*}
where $\alpha_3,\alpha_4$ are given in
\eqref{eq:omega asymptotics}, and $q$ in
    \eqref{eq:q}.
\end{lemma}

\begin{proof}
Since $\mathbb P_{(i,j)}(\tau=\infty)$ is a positive minimal harmonic function, Proposition~\ref{thm:main_2_complete} implies that its generating function is of the form $H_s(x,y)$ for some $s\in [x_2,X(y_2)]$ and $\alpha \not= 0$.
%
In order to identify the suitable parameter $s$, the key argument is a comparison with one-dimensional random walks, as follows. As $i\to\infty$, the survival probability of the random walk starting from $(i,1)$ converges to that of its projection onto the second coordinate. More precisely,
\begin{equation*}
    \lim_{i\to\infty} \mathbb{P}_{(i,1)} (\tau=\infty)
=1-\frac{\sum_k p_{k,-1}}{\sum_k p_{k,1}}>0.
\end{equation*}
Consequently, as $x\to 1$,
\begin{equation*}
    H_1(x,0)\sim
\frac{1-\frac{\sum_k p_{k,-1}}{\sum_k p_{k,1}}}{1-x}.
\end{equation*}
Since $s$ is the unique pole of $H_s(x,0)$ on $ [x_2,X(y_2)]$, we necessary have $s=1$.

On the other hand, it follows directly from \eqref{eq:our_result_shows} that as $x\to 1$,
\begin{equation*}
    H_1(x,0) \sim \frac{\alpha}{L(1,0)w'(1)(x-1)}.
\end{equation*}
Comparing the above asymptotic expressions yields
\begin{equation*}
    -\frac{\alpha}{L(1,0)w'(1)}
=1-\frac{\sum_k p_{k,-1}}{\sum_k p_{k,1}}.
\end{equation*}
Hence, as $t \to 0$
\begin{equation*}
    \alpha=-w'(1)\sum_{k,\ell}\ell p_{k,\ell}
\sim-m_2t\,w'(1).
\end{equation*}
The asymptotics for $w'(1)$ in Lemma~\ref{lem:w'(1) asymptotics} finally gives the result.
\end{proof}

\subsection{Identification of the normalized preharmonic function at zero drift}
\label{sec:arm_harm}

The final step is to obtain an expression for the positive harmonic function $V$ introduced in Section~\ref{subsec:harmonic_normalization} and normalized at infinity as in
\eqref{eq:normalized_brownian_harmonic}--\eqref{eq:V_normalization}. Let
\[
\mathcal V(x,y)
=\sum_{i,j\geq1}V(i,j)x^{i-1}y^{j-1}
\]
be its generating function.
Its representation up to a multiplicative constant follows from
\cite[Thm.~6 and Eq.~(2.5)]{Ra-14}, which is determined in the following lemma. It uses the function
\[
\widehat w(x)
=
\left(\frac{\pi}{\alpha_3}\right)^2
\left[
\sin^{-2}\left(
p\left(
\arcsin\frac{1}{\sqrt{\frac13+g(x)/\det\Sigma}}
-\frac{\pi}{2}
\right)
\right)-\frac13
\right],
\]
which is the limit of the function $w(x)$ in \eqref{eq:CGF} as $t\to0$.
\begin{lemma}
\label{lem:V_gf}
The generating function $\mathcal V$ is given by
\[
\mathcal V(x,y)
=\frac{\zeta}{L(x,y)}
\left(
\frac{1}{\widehat w(x)-\widehat w(1)}
-\frac{1}{\widehat w(X_0(y))-\widehat w(1)}
\right),
\]
where
\[
\zeta
=-\frac12\sqrt{\frac2\theta}
\left(\frac{2\pi}{\alpha_3}\right)^2
\left(-\frac{\sigma_2g'(1)}{4\det\Sigma}\right)^p
\frac{\Gamma(1+p)}{(\det\Sigma)^{(p-1)/2}}.
\]
\end{lemma}

Before embarking into the proof of Lemma~\ref{lem:V_gf}, we need to estimate the behavior of $\widehat w(x)$ around $x=1$:

\begin{lemma}
\label{lem:w hat asymptotics}
As $x$ and $y$ tend to $1$ from below, we have
\[
\begin{aligned}
\widehat w(x)-\widehat w(1)
&\sim
-\left(\frac{2\pi}{\alpha_3}\right)^2
\left(-\frac{g'(1)}{4\det\Sigma}\right)^p
(1-x)^p,\\
\widehat w(X_0(y))-\widehat w(1)
&\sim
\left(\frac{2\pi}{\alpha_3}\right)^2
\left(-\frac{\sigma_2g'(1)}
{4\sigma_1\det\Sigma}\right)^p
(1-y)^p.
\end{aligned}
\]
\end{lemma}
The limit $\widehat w$ of the conformal gluing function $w$ was computed
in \cite[Sec.~2.2]{FaRa-11}. The power-law exponent $p$ in Lemma~\ref{lem:w hat asymptotics} appears in
\cite[Eqs.~(2.9)--(2.11)]{FaRa-11} without the expression of the constant prefactor; Lemma~\ref{lem:w hat asymptotics} is a refinement of that previous result.

\begin{proof}
We use the logarithmic representation from the proof of \cite[Lem.~2.2]{FaRa-11}. With the branches continued from $z\in(0,1)$,
as $z\to0$ in any closed sector of $|\arg z|<\pi$, one has
\[
\sin^{-2}\left(
p\left(\arcsin(z^{-1/2})-\frac{\pi}{2}\right)
\right)
=
-\sinh^{-2}\left(
p\log\frac{1+\sqrt{1-z}}{\sqrt z}
\right)\sim -4\left(\frac z4\right)^p.
\]
Since $g(1)=-\det\Sigma/3$ and $g'(1)<0$,
\[
\frac13+\frac{g(x)}{\det\Sigma}
\sim-\frac{g'(1)}{\det\Sigma}(1-x).
\]
Substitution gives $\widehat w(1)=-\pi^2/(3\alpha_3^2)$
and the first equivalent in Lemma~\ref{lem:w hat asymptotics}.

For the second, the quadratic expansion of the kernel at $(1,1)$
shows that the two limiting slopes of $X(y)$ solve
$\sigma_1^2u^2+2\sigma_{12}u+\sigma_2^2=0$.
Consequently, for the two boundary values, as $y<1$ goes to $1$,
\[
1-X_0(y)\sim
\frac{\sigma_2}{\sigma_1}e^{\pm i\theta}(1-y).
\]
Applying the same expansion along these approaches and using
$e^{\pm ip\theta}=-1$ proves the second equivalent.
\end{proof}

\begin{proof}[Proof of Lemma~\ref{lem:V_gf}]
The gluing function in \cite[Eq.~(3.1)]{Ra-14} equals
$(\pi/\alpha_3)^2/(\widehat w-\widehat w(1))$,
up to an additive constant.
Thus the cited representation gives the formula for $\mathcal V$
with an unspecified constant $\zeta$.
In order to determine $\zeta$, fix $x,y>0$ and introduce the Laplace transforms
\[
\mathcal LV(x,y)
=\sum_{i,j\geq1}V(i,j)e^{-xi-yj}\quad \text{and}\quad 
\mathcal Lh(x,y)
=\int_0^\infty\int_0^\infty
h(u,v)e^{-xu-yv}\,du\,dv.
\]
With $V$ extended by zero on the coordinate axes, it follows from
\eqref{eq:V_normalization} and dominated convergence that
\[
\frac{1}{r^{p+2}}\mathcal LV\left(\frac xr,\frac yr\right)
=\int_0^\infty\int_0^\infty
\frac{V(\lfloor ru\rfloor,\lfloor rv\rfloor)}{r^p}
e^{-(x\lfloor ru\rfloor+y\lfloor rv\rfloor)/r}\,du\,dv\rightarrow \mathcal Lh(x,y).
\]
Indeed, the integrands converge pointwise for $u,v>0$ and,
by \cite[Lem.~13(b)]{DeWa-15}, are bounded for $r\geq1$ by
$C_{x,y}(1+u+v)^p e^{-xu-yv}$.

On the other hand, it is clear that
\[
\mathcal LV\left(\frac xr,\frac yr\right)
=e^{-(x+y)/r}\mathcal V(e^{-x/r},e^{-y/r}),
\]
and the quadratic expansion of the kernel \eqref{eq:def_L} gives
\[
L(e^{-x/r},e^{-y/r})
\sim
\frac{\sigma_1^2x^2+2\sigma_{12}xy+\sigma_2^2y^2}{2r^2}.
\]
Together with Lemmas~\ref{lem:V_gf} and~\ref{lem:w hat asymptotics}, this yields
\[
\frac{1}{r^{p+2}}\mathcal LV\left(\frac xr,\frac yr\right)
\longrightarrow
-\frac{2\zeta}{
\left(\frac{2\pi}{\alpha_3}\right)^2
\left(-\frac{\sigma_2g'(1)}{4\det\Sigma}\right)^p}
\frac{(\sigma_2/x)^p+(\sigma_1/y)^p}{
\sigma_1^2x^2+2\sigma_{12}xy+\sigma_2^2y^2}.
\]
Finally, we can compute explicitly the Laplace transform of the harmonic function $h$ (see also the appendix of \cite{Ra-14})\ to obtain the explicit formula
\[
\mathcal Lh(x,y)
=
\sqrt{\frac2\theta}
\frac{\Gamma(1+p)}{(\det\Sigma)^{(p-1)/2}}
\frac{(\sigma_2/x)^p+(\sigma_1/y)^p}{
\sigma_1^2x^2+2\sigma_{12}xy+\sigma_2^2y^2}.
\]
Comparing the two limits gives the stated value of $\zeta$.
\end{proof}

\subsection{Proof of Theorem~\ref{thm:main}}
\label{sec:proof_main}

We now prove Theorem~\ref{thm:main}, with the following expression for the constant: 
\begin{equation*}
         \kappa_{2,p} = \varkappa = \frac{\pi 2^{1-\pi/\theta}}{\Gamma(1+\pi/\theta) }.
     \end{equation*}

\begin{proof}
Lemma~\ref{lem:alpha_asymptotics} gives
\[
\frac{H_1(x,y)}{\alpha}= \frac{1}{\alpha}\sum\limits_{i,j\geq 1}\mathbb P_{(i,j)}(\tau=\infty)x^{i-1}y^{j-1}
=\frac{1}{L(x,y)}
\left(
\frac{1}{w(x)-w(1)}
-\frac{1}{w(X_0(y))-w(1)}
\right).
\]
We now show that as $t\to 0$, locally uniformly near $(0,0)$, we have \begin{equation}\label{eq:CV_discrete_conti}
    \frac{H_1(x,y)}{\alpha} 
\rightarrow \frac{\mathcal V(x,y)}{\zeta}.
\end{equation}
Extracting coefficients
by Cauchy's formula then yields for each fixed $i,j\geq1$,
\[
\mathbb P_{(i,j)}(\tau=\infty)
\sim \frac{\alpha}{\zeta}V(i,j).
\]
In order to prove \eqref{eq:CV_discrete_conti}, we fix $r>0$ sufficiently small so that the above expression of $H_1(x,y)/\alpha$ has no singularities on $(0,r]^2$. The convergence of $w$ to $\widehat{w}$, together with Lemma~\ref{lem:V_gf}, then yields the pointwise convergence of $H_1(x,y)/\alpha$ to $\mathcal V(x,y)/\zeta$ on $(0,r]^2$. Moreover, since $H_1(x,y)/\alpha$ is a bivariate series with non-positive coefficients, then for any $t>0$ small enough and $(x,y)$ near $(0,0)$, we have
\begin{equation*}
    \left|\frac{H_1(x,y)}{\alpha} \right| \leq \left| \frac{H_1(r,r)}{\alpha} \right|,
\end{equation*}
where the right-hand side is bounded for all $t$ sufficiently small by the pointwise convergence. Since $(0,r)^2$ is a set of uniqueness for holomorphic functions on the bidisc, Vitali's convergence theorem yields the desired locally uniform convergence.


To identify the prefactor, set $p=\pi/\theta$.
The asymptotics of $k'$ and $q$
following \eqref{eq:k'} and \eqref{eq:q} give
\[
\frac{q}{t^p}
\longrightarrow
\left(
\frac{-g'(1)(c_1+c_2)}{16\det\Sigma}
\right)^p.
\]
Combining this with the asymptotic formula for $\alpha$
in Lemma~\ref{lem:alpha_asymptotics}, the expression for
$\zeta$ in Lemma~\ref{lem:V_gf}, and the expression for
$h(m_1,m_2)$ in \eqref{eq:h-drift-direction}, we obtain
\[
\varkappa=\lim_{t\to0}\frac{\alpha}{\zeta h(m_1,m_2)t^p}=\frac{2\pi}{\alpha_3}\frac{\theta}{\sqrt{\det\Sigma}}\,\frac{2^{-p}}{\Gamma(1+p)}=\frac{\pi\,2^{1-p}}{\Gamma(1+p)},
\]
where the last equality uses
$\alpha_3=\theta/\sqrt{\det\Sigma}$ from
\eqref{eq:omega asymptotics}. This proves the result.
\end{proof}

\section{Illustrative examples}
\label{sec:explicit_examples}

For several explicit quarter-plane models, we derive
the small-drift asymptotics of the infinite survival
probability by elementary expansions of exact formulas.
These calculations provide independent checks of
Theorem~\ref{thm:main}, including the exponent and
leading coefficient, and make explicit the harmonic
factors $V$ and $h$.

Throughout these calculations, the starting point
$(i,j)\in\mathbb N^2$ and $m_1,m_2>0$ are fixed,
while the drift $t\cdot(m_1,m_2)$ tends to zero.
As in Section~\ref{subsec:harmonic_normalization},
$\Sigma$ denotes the covariance matrix \eqref{eq:def_sigma} of the limiting
centered walk, and $p=\pi/\theta$ is the homogeneity
degree of $h$, with $\theta$ given by \eqref{eq:def_theta}.

\subsection{The simple random walk: a quadratic harmonic function}
\label{subsec:example_simple}

Consider the simple random walk, illustrated in
Figure~\ref{fig:walk-step-sets}, with transition probabilities
\[
p_{1,0}=\frac14+\frac{m_1t}{2},\qquad
p_{-1,0}=\frac14-\frac{m_1t}{2},\qquad
p_{0,1}=\frac14+\frac{m_2t}{2},\qquad
p_{0,-1}=\frac14-\frac{m_2t}{2}.
\]
The drift is exactly $t\cdot(m_1,m_2)$.
By an independence argument after Poissonization,
the infinite survival probability factorizes into
two one-dimensional survival probabilities.
The classical gambler's ruin formula
(see also \cite[Cor.~8]{KuRa-11}) then gives
\[
\mathbb P_{(i,j)}(\tau=\infty)=
\left[1-\left(\frac{1-2m_1t}{1+2m_1t}\right)^i\right]
\left[1-\left(\frac{1-2m_2t}{1+2m_2t}\right)^j\right].
\]
Using the expansion
$\log\frac{1-2mt}{1+2mt}=-4mt+O(t^3)$,
we immediately obtain
\begin{equation}
    \label{eq:asymp_SRW_direct}\mathbb P_{(i,j)}(\tau=\infty)=16\,ij\,m_1m_2\,t^2+O(t^3).
\end{equation}
This asymptotic formula illustrates precisely
Theorem~\ref{thm:main}. Indeed, here
$\Sigma=\frac12 I_2$, so $\theta=\pi/2$ and $p=2$.
With the normalization of
Section~\ref{subsec:harmonic_normalization},
the two harmonic factors are
\[
V(i,j)=\frac8{\sqrt\pi}\,ij
\qquad\text{and} \qquad 
h(m_1,m_2)=\frac8{\sqrt\pi}\,m_1m_2.
\]
Thus, in this particular case, the discrete and Brownian
harmonic functions coincide on lattice points.
Up to their common multiplicative factor $8/\sqrt\pi$,
they are the discrete and Brownian Martin kernels
at infinity normalized at $(1,1)$.

\subsection{Two cubic examples: (non-)homogeneous harmonic functions}
\label{subsec:examples_cubic}

\paragraph{The tandem walk.}
Consider the tandem model, illustrated in
Figure~\ref{fig:walk-step-sets}, with three possible
jumps $(1,0)$, $(0,-1)$ and $(-1,1)$, of respective
probabilities $a,b,c$, where
\[
a=\frac13+\frac{2m_1+m_2}{3}t,\qquad
b=\frac13-\frac{m_1+2m_2}{3}t,\qquad
c=\frac13+\frac{m_2-m_1}{3}t.
\]
These probabilities sum to one, and the drift is exactly
$t\cdot(m_1,m_2)$, since $a-c=m_1t$ and $c-b=m_2t$.
In particular, $b<c<a$ for sufficiently small $t>0$.
By \cite[Cor.~8]{KuRa-11}, the infinite survival
probability admits the following six-term expression:
\[
\mathbb P_{(i,j)}(\tau=\infty)=1-\left(\frac bc\right)^j
+\left(\frac ba\right)^i\left(\frac bc\right)^j
-\left(\frac ba\right)^{i+j}
+\left(\frac ca\right)^i\left(\frac ba\right)^j
-\left(\frac ca\right)^i.
\]
Expanding the above expression as $t\to0$, we observe
that the terms of orders $0$, $1$ and $2$ cancel,
yielding
\[
\mathbb P_{(i,j)}(\tau=\infty)=\frac{27}{2}\,ij(i+j)\,
m_1m_2(m_1+m_2)t^3+O(t^4).
\]
This asymptotic formula illustrates precisely
Theorem~\ref{thm:main}. Indeed, the covariance matrix
of the centered walk is
$\Sigma=\frac13\bigl(
\begin{smallmatrix}2&-1\\-1&2\end{smallmatrix}
\bigr)$,
so $\theta=\pi/3$ and $p=3$.
Moreover, the two normalized harmonic factors are given by
\[
V(i,j)=\frac{18}{\sqrt\pi}\,ij(i+j)\qquad\text{and} \qquad 
h(m_1,m_2)=\frac{18}{\sqrt\pi}\,
m_1m_2(m_1+m_2).
\]
As in the preceding example, the discrete and Brownian harmonic functions coincide.

\paragraph{A model with cubic, non-homogeneous discrete harmonic function.}
The preceding tandem model has a homogeneous discrete
harmonic function, which coincides with its normalized
Brownian counterpart on lattice points. However, this need
not be the case in general.
To illustrate this distinction, consider the five-step
walk with jumps $(1,0)$, $(0,1)$, $(-1,-1)$, $(-1,1)$
and $(1,-1)$, of respective probabilities
$1/7$, $1/7$, $1/7$, $2/7$ and $2/7$.
Its covariance matrix is
$
\Sigma=\frac37
\bigl(
\begin{smallmatrix}2&-1\\-1&2\end{smallmatrix}
\bigr)$.
As for the tandem model, we have $\theta=\pi/3$
and $p=3$, so the two models share the same
Brownian harmonic function, up to normalization.
Here, the normalized Brownian harmonic function is
$h(x,y)=\frac{14\sqrt7}{3\sqrt\pi}\,xy(x+y)$.
In contrast, a direct computation shows that
\[
V(i,j)=\frac{14\sqrt7}{3\sqrt\pi}\,
ij\left(i+j-\frac23\right)
\]
is a positive discrete harmonic function, vanishing
on the boundary of the quarter plane and normalized
according to \eqref{eq:V_normalization}.
In particular, unlike the tandem model, this
function is not homogeneous and therefore does not
coincide with its Brownian counterpart.

\subsection{The Gouyou--Beauchamps model: a quartic harmonic function}
\label{subsec:example_gouyou}

Finally, consider the Gouyou--Beauchamps model, illustrated
in Figure~\ref{fig:walk-step-sets}, with four possible
jumps $(-1,0)$, $(1,0)$, $(-1,1)$ and $(1,-1)$.
Put
$
r=m_1t$, $s=(m_1+2m_2)t$, 
and choose
\[
\begin{aligned}
p_{-1,0}&=\frac{(1-r)(1-s)}4,&
p_{1,0}&=\frac{(1+r)(1+s)}4,\\
p_{-1,1}&=\frac{(1-r)(1+s)}4,&
p_{1,-1}&=\frac{(1+r)(1-s)}4.
\end{aligned}
\]
These probabilities sum to one, and the drift is exactly
$t\cdot(m_1,m_2)$.

Moreover, the relation
$p_{-1,0}p_{1,0}=p_{-1,1}p_{1,-1}$
ensures that the associated group has order eight in the sense of \cite{KuRa-11}.
By \cite[Cor.~8]{KuRa-11}, the infinite survival
probability admits the following eight-term expression, with
$R=\frac{1-r}{1+r}$ and $S=\frac{1-s}{1+s}$:
\begin{equation*}
\mathbb P_{(i,j)}(\tau=\infty)=1-\left(\frac{S}{R}\right)^j
+S^i\left(\frac{S}{R}\right)^j
-S^{i+2j}+R^iS^{i+2j}
-(RS)^{i+j}+R^{i+j}S^j-R^i.
\end{equation*}
Expanding this expression as $t\to0$, we observe
that the terms of orders $0$, $1$, $2$ and $3$
cancel, yielding
\[
\mathbb P_{(i,j)}(\tau=\infty)=\frac{32}{3}\,ij(i+j)(i+2j)\,
m_1m_2(m_1+m_2)(m_1+2m_2)t^4+O(t^5).
\]
This asymptotic formula illustrates
Theorem~\ref{thm:main}. Indeed, the covariance matrix
of the centered walk is
$\Sigma=
\bigl(\begin{smallmatrix}
    1&-1/2\\
-1/2&1/2\end{smallmatrix}
\bigr)
$
so $\theta=\pi/4$ and $p=4$.
Moreover, the two normalized harmonic factors are
\[
V(i,j)=\frac{32\sqrt2}{\sqrt\pi}\,
ij(i+j)(i+2j)\quad \text{and}\quad 
h(m_1,m_2)=\frac{32\sqrt2}{\sqrt\pi}\,
m_1m_2(m_1+m_2)(m_1+2m_2).
\]

Both the six-term and the eight-term expressions are instances of a formula of
Lecouvey, Lesigne and Peign\'e \cite[Cor.~7.4.3]{LeLePe-12}, which expresses the
survival probability of random walks associated with minuscule representations
(here, of $\mathfrak{sl}_3$ and $\mathfrak{sp}_4$) as an alternating sum over the
Weyl group, of order six and eight respectively.

It is worth noting that the eight-term expression
above has a natural counterpart in the Brownian setting.
Indeed, since $\theta=\pi/4$, the covariance-normalized
quadrant is a Weyl chamber associated with a dihedral
reflection group of order eight (type $B_2$).
More generally, Biane, Bougerol and O'Connell
\cite[Sec.~5.2]{Biane-05} show that the reflection
principle yields an exact finite alternating sum
for the infinite survival probability of Brownian
motion with drift in a Weyl chamber.

\section{Precise small-drift asymptotics for the Brownian survival probability}
\label{sec:brownian}

In the Brownian setting, we obtain the exact asymptotics of the infinite survival probability \eqref{eq:BM_asymp_survi} from classical results on the heat kernel of cones.

Let $d\geq2$ and $C\subset\mathbb R^d$ a normal cone in the sense of \cite{GaRa-14},
and let $u$ and $p$ be defined and normalized as in
Section~\ref{subsec:harmonic_normalization}, see \eqref{eq:brownian-p-u}.
Set $\alpha_1=p+d/2-1$. For $\vec d\in C$, denote by $\mathbb P_x^{\,\vec d}$
the law of the Brownian motion
$B_s=x+W_s+\vec d\,s$ with drift $\vec d$ and
starting point $x$, and let $\tau_C$ be its first
exit time from $C$.

\begin{proposition}
\label{prop:brownian-small-drift}
Let $x,m\in C$ be fixed. If $\vec d=tm+o(t)$
as $t\to0$, then
\begin{equation}\label{eq:brownian-small-drift}
\mathbb P_x^{\,\vec d}(\tau_C=\infty)
\sim \kappa_{d,p}\,t^p u(x)u(m),\qquad
\kappa_{d,p}
=\frac{2^{1-p}\pi^{d/2}}{\Gamma(p+d/2)}.
\end{equation}
\end{proposition}
In particular, contrary to the discrete setting (see Theorem~\ref{thm:main}), the same harmonic function is evaluated at the starting point and at the asymptotic drift direction.

\begin{proof}
Let $p^C(s,x,y)$ denote the heat kernel of standard Brownian motion killed upon exiting the cone $C$.
Theorem~C of \cite{GaRa-14} gives the identity
\begin{equation}\label{eq:brownian-exact-survival}
\mathbb P_x^{\,\vec d}(\tau_C=\infty)
=(2\pi)^{d/2}
\exp\left(\frac{|x-\vec d|^2}{2}\right)
p^C(1,x,\vec d).
\end{equation}
On the other hand, Lemma~7 of the same paper
asserts that, as $y\to0$ within $C$,
\begin{equation}\label{eq:brownian-kernel-origin}
p^C(1,x,y)
\sim \frac{u(x)u(y)}
{2^{\alpha_1}\Gamma(\alpha_1+1)}
\exp\left(-\frac{|x|^2+|y|^2}{2}\right).
\end{equation}
The heat kernel asymptotics \eqref{eq:brownian-kernel-origin}  follows from
the eigenfunction expansion of $p^C$ and the
small-argument expansion
$I_{\alpha_1}(z)\sim
(z/2)^{\alpha_1}/\Gamma(\alpha_1+1)$
of the modified Bessel function.

Combining \eqref{eq:brownian-exact-survival}
and \eqref{eq:brownian-kernel-origin} yields
\[
\mathbb P_x^{\,\vec d}(\tau_C=\infty)
\sim
\frac{(2\pi)^{d/2}}
{2^{\alpha_1}\Gamma(\alpha_1+1)}
e^{-\langle x,\vec d\rangle}
u(x)u(\vec d).
\]
Since $\vec d=tm+o(t)$ and $u$ is
continuous and homogeneous of degree $p$,
we have $u(\vec d)\sim t^p u(m)$, while
$e^{-\langle x,\vec d\rangle}\to1$.
Finally, $\alpha_1=p+d/2-1$, which gives
the constant in \eqref{eq:brownian-small-drift}.
\end{proof}

\paragraph{General covariance.}
The above results (in particular Proposition~\ref{prop:brownian-small-drift})\ are stated for Brownian motion with identity covariance matrix. More generally, for any fixed positive-definite covariance matrix $\Sigma$, the linear transformation $z=\Sigma^{-1/2}x$ reduces the problem to standard Brownian motion in the transformed cone $\Sigma^{-1/2}C$. The preceding asymptotic results therefore apply directly after this change of
coordinates.

\paragraph{Planar cones.}
For a planar wedge
$\mathcal C_\beta=\{(r,\phi):r>0,\ 0<\phi<\beta\}$
of opening angle $\beta\in(0,2\pi)$, one has $p=\pi/\beta$ and
$\varphi_1(\phi)=\sqrt{2/\beta}\,\sin(p\phi)$, see \eqref{eq:brownian-p-u} and more generally Section~\ref{subsec:harmonic_normalization}.
Thus, if $x=(r,\phi)$ and $m=(\rho,\psi)$
are expressed in polar coordinates, we have
\[
\mathbb P_x^{\,tm}(\tau_C=\infty)
\sim\frac{2^{2-p}\pi}{\beta\,\Gamma(p+1)}
t^p(r\rho)^p\sin(p\phi)\sin(p\psi).
\]
For the positive quadrant ($\beta=\pi/2$, $p=2$),
this becomes
\[
\mathbb P_{(x_1,x_2)}^{\,t(m_1,m_2)}
(\tau_C=\infty)
\sim4t^2x_1x_2m_1m_2,
\]
consistent with the exact formula
$(1-e^{-2tm_1x_1})(1-e^{-2tm_2x_2})$
obtained by independence; compare with \eqref{eq:asymp_SRW_direct} in the discrete, uncorrelated case (the factor $16$ instead of $4$ comes from the covariance).

\section{Minimal harmonic functions and boundary regimes}
\label{sec:limitations}

Theorem~\ref{thm:main} concerns the infinite survival probability when the drift tends to zero along a fixed direction in the interior of the cone. We now explain how these asymptotics extend to other minimal harmonic functions (Section~\ref{subsec:other_harmonic}). We then use the simple random walk in the quadrant to examine two boundary regimes: tangential approaches of the drift to the boundary (Section~\ref{subsec:tangential_drift}), and extreme directions on the Martin boundary (Section~\ref{subsec:extreme_martin}).

\subsection{Beyond survival probabilities: minimal harmonic functions}
\label{subsec:other_harmonic}

We extend survival probability asymptotics to positive minimal harmonic functions associated with interior directions by expressing these functions in terms of survival probabilities for random walks transformed by an exponential change of measure.

\paragraph{The quarter plane case.}
Consider a random walk on $\mathbb Z^2$ with increment distribution $\mu$, and, following the hypotheses formulated in   \cite{Ig-10},
 we assume that:
\begin{itemize}
\item The random walk is irreducible on $\mathbb Z^2$ and
has a non-zero drift;
\item The random walk killed upon leaving the positive
quadrant is irreducible;
\item The increment distribution has finite
exponential moments of all orders;
\item Both coordinate projections are aperiodic.
\end{itemize}
Let the Laplace transform of the increment distribution be 
\[
\Phi(a)=\sum_{z\in\mathbb Z^2}
\mu(z)e^{\langle a,z\rangle}, \qquad a\in\mathbb R^2,
\]
and introduce the level set
\[
\Gamma^+=
\left\{
a\in\mathbb R^2:
\Phi(a)=1,\quad
\nabla\Phi(a)\in(0,\infty)^2
\right\}.
\]
See Figure~\ref{fig:Gamma_plus} for various examples of sets $\Gamma^+$. Finally, for $a\in \Gamma^+$, let $\mathbb P^a$ denote the law of the random walk
with increment distribution
$\mu_a(z)=e^{\langle a,z\rangle}\mu(z)$.

The following proposition combines the Martin boundary
description of \cite{Ig-10} (see in particular \cite[Prop.~3.1 and Prop.~4.1]{Ig-10})\ with a standard minimality
argument. It shows that the study of minimal harmonic
functions reduces to that of infinite survival
probabilities for exponentially tilted random walks.
\begin{proposition}
\label{prop:minimal_survival_representation}
Under the above assumptions, for every $a\in\Gamma^+$,
the function
\[
h_a(x)=e^{\langle a,x\rangle}
\mathbb P_x^a(\tau=\infty)
\]
is a strictly positive minimal harmonic function for the
killed random walk associated with the distribution $\mu$. Moreover, every positive minimal
harmonic function associated with an interior  direction is a positive multiple of one of these functions.
\end{proposition}

We now derive the consequences in the
vanishing-drift regime. Consider a family of random walks with Laplace transform $\Phi_t$, 
drift
$\vec d(t)=t\cdot m+o(t)$, with $m\in(0,\infty)^2$,
and limiting positive-definite covariance matrix
$\Sigma$. 
For each fixed direction in the quadrant
$q\in(0,\infty)^2$ with $|q|=1$, let $a_t(q)$
be the unique parameter satisfying
\[
\Phi_t(a_t(q))=1,
\qquad
\frac{\nabla\Phi_t(a_t(q))}
{|\nabla\Phi_t(a_t(q))|}=q;
\] see Figure~\ref{fig:Gamma_plus}.
Based on Proposition~\ref{prop:minimal_survival_representation}, we define the corresponding minimal harmonic functions
by
\[
h_{t,q}(x)=
e^{\langle a_t(q),x\rangle}
\mathbb P_x^{a_t(q)}(\tau=\infty).
\]
We use the normalization of $V$ and $h$
fixed in Section~\ref{subsec:harmonic_normalization}.

\begin{figure}
\begin{center}
\begin{tabular}{@{}c@{\hspace{7mm}}c@{}}
\resizebox{5.5cm}{!}{\input{gamma_plus.tikz}} &
\resizebox{5.5cm}{!}{\input{gamma_plus_rescaled.tikz}}\\[2mm]
\small Original coordinates & \small Rescaled coordinates
\end{tabular}
\end{center}
\caption{The sets $\Gamma^+$ for the simple random walk with
$p_{1,0}=p_{0,1}=1/4+t/2$ and
$p_{-1,0}=p_{0,-1}=1/4-t/2$, whose drift is $(t,t)$.
The four curves correspond to $t=0.4,0.2,0.1,0.05$.
All arcs pass through the origin and shrink towards it as
$t\to0$. Open circles mark the excluded endpoints, where
one component of $\nabla\Phi$ vanishes. The right display shows the rescaled sets $t^{-1}\Gamma^+$
and their convergence, as $t\to0$, to the limiting circular arc
shown as a black dashed curve.}
\label{fig:Gamma_plus}
\end{figure}

\begin{proposition}
\label{prop:minimal_small_drift}
Assume that the original and exponentially tilted
families satisfy the hypotheses of
Theorem~\ref{thm:main}, as well as those of
Proposition~\ref{prop:minimal_survival_representation}.
Then, for every fixed interior direction $q$ and
every fixed $x\in\mathbb N^2$, as $t\to0$,
\[
h_{t,q}(x)\sim
\kappa_{2,p}t^p V(x)h(\rho(q)q),
\]
where $\kappa_{2,p}$ is the same constant as in Theorem~\ref{thm:main} and
$\rho(q)=
\sqrt{\frac{m^\top\Sigma^{-1}m}
{q^\top\Sigma^{-1}q}}$.
In particular, for any fixed interior lattice points
$x,x_0$, we have
\[
\lim_{t\to0}
\frac{h_{t,q}(x)}{h_{t,q}(x_0)}
=
\frac{V(x)}{V(x_0)}.
\]
\end{proposition}

In the quarter plane, the extreme directions of the
Martin boundary require a different representation,
since the corresponding tilted drift lies on the
boundary and its infinite survival probability vanishes.
We discuss this issue in
Section~\ref{subsec:extreme_martin}.
\begin{proof}[Proof of Proposition~\ref{prop:minimal_small_drift}]
We first determine the behavior of the
exponential tilting parameter.
A Taylor expansion gives, locally uniformly
in $\eta\in\mathbb R^2$,
\[
\Phi_t(t\eta)
=
1+t^2\left(
\langle m,\eta\rangle+
\frac12\eta^\top\Sigma\eta
\right)+o(t^2).
\]
Consequently, the rescaled level set
$\Phi_t(a)=1$ converges to the ellipse
$\langle m,\eta\rangle+
\frac12\eta^\top\Sigma\eta=0$, as already mentioned in \eqref{eq:limiting_ellipse}.
For a fixed interior direction $q$, the
corresponding tilting parameter satisfies
\[
a_t(q)=t\eta(q)+o(t),
\qquad
\eta(q)=\Sigma^{-1}(\rho(q)q-m).
\]
Indeed, $\eta(q)$ belongs to the limiting
ellipse and its outward normal is parallel
to $q$.
The drift of the tilted walk therefore satisfies
\[
\nabla\Phi_t(a_t(q))
=t\rho(q)q+o(t).
\]
In particular, it tends to zero along a
fixed direction strictly inside the quadrant.
Moreover, since $a_t(q)\to0$, the tilted
walk has the same limiting centered
increment distribution as the original walk,
and hence the same exponent $p$ and normalized
harmonic functions $V$ and $h$.

Applying Theorem~\ref{thm:main} to the
tilted family gives
$
\mathbb P_x^{a_t(q)}(\tau=\infty)
\sim
\kappa_{2,p}t^p V(x)h(\rho(q)q)$.
Finally,
$e^{\langle a_t(q),x\rangle}\to1$,
which proves the first assertion.
The convergence of the ratios follows
immediately.
\end{proof}

\paragraph{Extension to general cones.}
The exponential change of measure is not specific to the quadrant. In any cone, under suitable irreducibility and moment assumptions,
\begin{equation*}
h_a(x)=e^{\langle a,x\rangle}\mathbb P_x^a(\tau_C=\infty)
\end{equation*}
is positive harmonic whenever $\Phi(a)=1$ and the tilted drift points inside $C$
\cite{Du-14,Ig-24}. For general open cones, including non-convex ones, \cite{Ig-24} relates the Martin kernels of interior directions to such survival probabilities. Small-drift survival estimates would therefore extend to these
harmonic functions, as in Proposition~\ref{prop:minimal_small_drift}.

For walks associated with minuscule representations, Despax \cite{Des-18} establishes a related convergence of conditioned transition probabilities to those of the conditioned centered walk as the drift tends to zero from the interior of a Weyl chamber.

\subsection{Tangential approaches to the boundary}
\label{subsec:tangential_drift}

Consider again the simple random walk with jumps
$(\pm1,0)$ and $(0,\pm1)$, with probabilities
\begin{equation}
\label{eq:lim_four_step_prob}
p_{1,0}=\frac14+\frac a2,\quad
p_{-1,0}=\frac14-\frac a2,\quad
p_{0,1}=\frac14+\frac b2,\quad
p_{0,-1}=\frac14-\frac b2,
\end{equation}
where $0<a,b<1/2$. The drift is $(a,b)$, and the
limiting covariance matrix is $\frac12 I_2$.
As in Section~\ref{subsec:example_simple}, the infinite
survival probability satisfies
\[
\mathbb P_{(i,j)}(\tau=\infty)=
\left[1-\left(\frac{1-2a}{1+2a}\right)^i\right]
\left[1-\left(\frac{1-2b}{1+2b}\right)^j\right].
\]
Since
$1-\bigl(\frac{1-2z}{1+2z}\bigr)^k
\sim4kz$ as $z\to0$,
we obtain, as soon as $(a,b)\to(0,0)$ with $a,b>0$,
\[
\mathbb P_{(i,j)}(\tau=\infty)\sim16\,ij\,ab.
\]
In particular, when $(a,b)=t\cdot(m_1,m_2)$,
with $m_1,m_2>0$ fixed, we recover the quadratic
decay of Theorem~\ref{thm:main}.
However, a different behavior may occur when
the direction of the drift varies with $t$.
Writing
$r=\sqrt{a^2+b^2}$, we obtain
\[
\mathbb P_{(i,j)}(\tau=\infty)\sim16ij\,r^2
\frac{ab}{a^2+b^2}.
\]
The angular factor tends to zero when the drift
approaches the origin tangentially to either axis.
Thus, such an approach may lead to a faster decay
than the quadratic law associated with a fixed
interior direction.

A different situation arises when $a=t\to0$
while $b=b_0\in(0,1/2)$ remains fixed. In this case,
\[
\mathbb P_{(i,j)}(\tau=\infty)\sim4it
\left[
1-\left(\frac{1-2b_0}{1+2b_0}\right)^j
\right].
\]
Here the drift converges to the non-zero boundary
point $(0,b_0)$, rather than to the origin.
The resulting linear decay reflects an effective
one-dimensional behavior and should not be
confused with a tangential approach to zero drift.

\subsection{Extreme directions on the Martin boundary}
\label{subsec:extreme_martin}

The representation of Section~\ref{subsec:other_harmonic}
does not directly apply to the extreme Martin directions:
the corresponding tilted drift lies on the boundary of
the quadrant, and its infinite survival probability vanishes. 
We illustrate how to recover the associated harmonic
functions for the simple random walk of
Section~\ref{subsec:tangential_drift}.
Set
$\lambda_-=2\sqrt{p_{1,0}p_{-1,0}}$ and
$\lambda_+=1-2\sqrt{p_{0,1}p_{0,-1}}$.
For $\lambda\in(\lambda_-,\lambda_+)$, let
$r_+>r_-$ and $s_+>s_-$ be the positive roots of
\[
p_{1,0}r^2-\lambda r+p_{-1,0}=0
\qquad\text{and}\qquad
p_{0,1}s^2-(1-\lambda)s+p_{0,-1}=0.
\]
Up to positive multiplicative constants, the minimal
harmonic functions associated with interior Martin
directions are
$h_\lambda(i,j)
=(r_+^i-r_-^i)(s_+^j-s_-^j)$,
see \cite{Ig-10,LeRa-16}.
This agrees with the exponential-tilting representation of Section~\ref{subsec:other_harmonic},
with parameter $(\log r_+,\log s_+)$.

At the two endpoints, however, one pair of roots
coalesces, and the expression vanishes.
The corresponding non-zero harmonic functions are
obtained by taking limits, namely
\[
\begin{aligned}
h_{\mathrm{vert}}(i,j)
&=\lim_{\lambda\to\lambda_-}
  \frac{h_\lambda(i,j)}{r_+-r_-}
 =i\left(\frac{p_{-1,0}}{p_{1,0}}\right)^{\frac{i-1}{2}}
  \bigl(s_+(\lambda_-)^j-s_-(\lambda_-)^j\bigr),\\
h_{\mathrm{hor}}(i,j)
&=\lim_{\lambda\to\lambda_+}
  \frac{h_\lambda(i,j)}{s_+-s_-}
 =\bigl(r_+(\lambda_+)^i-r_-(\lambda_+)^i\bigr)
  j\left(\frac{p_{0,-1}}{p_{0,1}}\right)^{\frac{j-1}{2}}.
\end{aligned}
\]
These functions correspond to the vertical and
horizontal extreme Martin directions, respectively.

Let $a=tm_1$ and $b=tm_2$ in
\eqref{eq:lim_four_step_prob}, with $m_1,m_2>0$ fixed,
and set $M=\sqrt{m_1^2+m_2^2}$.
For fixed $i,j\geq1$, a direct expansion gives
\[
h_{\mathrm{vert}}(i,j)
\sim h_{\mathrm{hor}}(i,j)
\sim 4Mij\,t.
\]
With the chosen normalizations, the endpoint functions
thus vanish linearly, whereas the survival representation
gives quadratic decay for fixed interior Martin directions.

This difference depends on normalization: after division
by their value at $(1,1)$, both endpoint functions converge
to the same limit as the interior ones,
\[
\frac{h_{\mathrm{vert}}(i,j)}
     {h_{\mathrm{vert}}(1,1)}
\rightarrow ij
\qquad\text{and}\qquad 
\frac{h_{\mathrm{hor}}(i,j)}
     {h_{\mathrm{hor}}(1,1)}
\rightarrow ij.
\]

\subsection*{Acknowledgments}
Both authors thank Vitali Wachtel for suggesting the problem studied in this paper.
They gratefully acknowledge the Vietnam Institute for Advanced Study
in Mathematics in Hanoi and the Industrial University of Ho Chi Minh City
for their excellent working conditions. KR is supported by the project RAWABRANCH
(\href{https://anr.fr/Projet-ANR-23-CE40-0008}{ANR-23-CE40-0008}),
funded by the French National Research Agency.

\subsection*{Use of AI and computational tools}
This project began in November 2025; all mathematical ideas, results and proof structures were conceived by the authors before any use of AI, which started in September 2026. AI tools then assisted, alongside Maple, with symbolic computations (notably the asymptotic expansions), proved useful in identifying and clarifying arguments used in the proofs, and helped polish the text and figures. The authors take full responsibility for the content.

\bibliographystyle{abbrv} 
\bibliography{persist}

\end{document}